\documentclass[11pt]{amsart}
\usepackage[T1]{fontenc}
\usepackage{lmodern}
\usepackage{amsmath,amssymb,amsthm,mathtools,mathrsfs}
\usepackage[a4paper,margin=29mm]{geometry}
\usepackage{microtype}
\usepackage{xcolor}
\usepackage{hyperref}
\usepackage{fancyhdr}
\usepackage{etoolbox}
\hypersetup{colorlinks=true,linkcolor=black,citecolor=black,urlcolor=blue!45!black}
\allowdisplaybreaks
\numberwithin{equation}{section}
\newtheorem{theorem}{Theorem}[section]
\newtheorem*{theorem*}{Theorem}
\newtheorem{proposition}[theorem]{Proposition}
\newtheorem{lemma}[theorem]{Lemma}
\newtheorem{corollary}[theorem]{Corollary}
\theoremstyle{definition}
\newtheorem{definition}[theorem]{Definition}
\newtheorem{example}[theorem]{Example}
\theoremstyle{remark}
\newtheorem{remark}[theorem]{Remark}
\newtheorem*{proposition*}{Proposition}
\newtheorem*{lemma*}{Lemma}
\newtheorem*{example*}{Example}
\newtheorem*{remark*}{Remark}
\newcommand{\dd}{\mathrm d}
\newcommand{\vp}{\dot\partial}
\newcommand{\tb}{T^{1,0}M\setminus\{0\}}
\newcommand{\E}{\mathcal E}

\newcommand{\Hol}{\operatorname{Hol}}

\makeatletter
\patchcmd{\@setauthors}{\MakeUppercase{\authors}}{\authors}{}{}
\makeatother

\fancypagestyle{authorspage}{%
  \fancyhf{}%
  \fancyhead[C]{\small Jinling Li and Chunhui Qiu}%
  \fancyfoot[C]{\thepage}%
}
\fancypagestyle{titlepage}{%
  \fancyhf{}%
  \fancyfoot[C]{\thepage}%
}
\title{Geometry of K\"ahler--Finsler Manifolds}
\author{Jinling Li}
\address{Jinling Li: School of Science, Jimei University, Xiamen 361021, China}
\email{lijl@jmu.edu.cn}

\author{Chunhui Qiu}
\address{Chunhui Qiu: School of Mathematical Sciences, Xiamen University,
  Xiamen 361005, China}
\email{chqiu@xmu.edu.cn}

\thanks{This work is supported by  the National Natural Science
Foundation of China (Grant Nos. 12431005, 12371081, 12471080) and the Natural Science Foundation of
Fujian Province (Grant No. 2025J01350).}
\date{}
\begin{document}
\begin{abstract}
In this paper, we prove that every smooth strongly pseudoconvex
K\"ahler--Finsler metric is a K\"ahler--Berwald metric.  We also obtain
that a strongly pseudoconvex K\"ahler--Berwald metric with
constant nonzero holomorphic sectional curvature is Hermitian. Moreover, we classify complete simply connected
K\"ahler--Finsler manifolds with constant holomorphic
sectional curvature. Furthermore,
for a smooth strongly pseudoconvex K\"ahler--Berwald metric
$F$, we construct a compatible K\"ahler metric $h$ whose
Chern connection agrees with the complex Rund connection
of $F$.  We compare the Kobayashi curvatures and  holomorphic sectional curvatures of $F$ and $h$.
If the Kobayashi curvature of $F$ is strictly positive or strictly
negative   at one point,  then $F$ is Hermitian on the
connected component containing that point. We also prove that
a compact connected K\"ahler--Finsler manifold of complex
dimension at least two with positive orthogonal
Kobayashi curvature is biholomorphic to complex projective
space.   By comparing holomorphic sectional curvatures,  we
show that a compact connected K\"ahler--Finsler manifold with
positive holomorphic sectional curvature is projective and
rationally connected.
Finally, for a compact connected K\"ahler--Finsler manifold
$(M,F)$ with nonnegative Kobayashi curvature, we describe its
universal cover $(\widetilde M,\widetilde F)$. We use holonomy
invariants to classify the K\"ahler--Berwald metrics on
$\widetilde M$ that are compatible with the lifted K\"ahler
metric $\widetilde h$.
\end{abstract}
\maketitle
\thispagestyle{titlepage}

\section{Introduction}
A complete simply connected K\"ahler manifold with constant
holomorphic sectional curvature is a complex projective space,
a complex Euclidean space, or a complex hyperbolic space,
according as the curvature is positive, zero, or negative (\cite{Hawley1953,Igusa1954,Lu1966,KN}).
Mori \cite{Mori1979} and Siu--Yau \cite{SiuYau1980} proved the Frankel conjecture. They showed that a compact K\"ahler
manifold with positive holomorphic bisectional curvature is
biholomorphic to complex projective space. Mok \cite{Mok1988} proved the
generalized Frankel conjecture. He showed that
when the holomorphic bisectional curvature is nonnegative, the
universal cover splits as a product of a flat factor, projective
spaces, and higher-rank compact Hermitian symmetric spaces.

Gu and Zhang \cite{GuZhang2010} extended Mok's theorem on the generalized Frankel
conjecture to compact K\"ahler manifolds of complex dimension
at least two with nonnegative orthogonal holomorphic bisectional curvature.
Using the method of Siu and Yau, Feng, Liu, and Wan \cite{FengLiuWan2017} proved
directly that a compact connected K\"ahler manifold of complex
dimension $n\geq 2$ with positive orthogonal holomorphic
bisectional curvature is biholomorphic to $\mathbb{CP}^n$.

Yang  \cite{Yang2018} proved that a compact K\"ahler manifold with positive
holomorphic sectional curvature is projective and rationally
connected.  Tosatti and Yang \cite{TosattiYang2017}
proved that the canonical bundle is nef when the holomorphic
sectional curvature is nonpositive and ample when it is
negative. Wu and Yau \cite{WuYau2016} proved the
ampleness result in the projective case.
Diverio and Trapani \cite{DiverioTrapani2019} showed that ampleness also holds when the
curvature is nonpositive everywhere and negative in every
nonzero direction at some point.

Chern  \cite{Chern1996}  described Finsler geometry as ``Riemannian geometry
without the quadratic restriction''.
On a bounded strongly convex domain $D\subset\mathbb C^n$ with
smooth boundary, Lempert \cite{Lempert1981} proved that the
infinitesimal Kobayashi and Carath\'eodory metrics coincide
and are smooth away from the zero section. The common metric
is strongly pseudoconvex. Abate and Patrizio \cite{AP,AP97}
showed that it is weakly K\"ahler--Finsler and has constant
holomorphic sectional curvature $-4$.
Li, Li, and Qiu \cite{LiLiQiu2026}  proved that the Kobayashi metric on $D$ is
K\"ahler--Finsler if and only if $D$ is biholomorphic to the
unit ball.
This result motivates our study of the rigidity of smooth
strongly pseudoconvex K\"ahler--Finsler metrics. We consider the following
three problems.

\begin{description}
\item[\textbf{Problem 1}]
Study the rigidity of smooth strongly pseudoconvex
K\"ahler--Finsler metrics with constant holomorphic sectional
curvature. In particular, classify complete simply connected
manifolds with such metrics.

\item[\textbf{Problem 2}]
Study the Frankel conjecture and the generalized Frankel conjecture for compact K\"ahler--Finsler manifolds.

\item[\textbf{Problem 3}]
Is a compact K\"ahler--Finsler manifold with positive
holomorphic sectional curvature projective and rationally
connected?
\end{description}

\smallskip
\noindent\textbf{Berwald rigidity and a compatible K\"ahler metric.}
Let $T^i_{jk}$ be the horizontal torsion of the
Chern--Finsler connection. The K\"ahler--Finsler condition is
$v^jT^i_{jk}=0$. Chen and Shen \cite{CS09} proved that this
condition is equivalent to $T^i_{jk}=0$.
A complex Finsler metric is complex Berwald if the horizontal
coefficients of its Chern--Finsler connection depend only on
the base point. We call it K\"ahler--Berwald if it also
satisfies the K\"ahler--Finsler condition.

Zhong and his coauthors constructed many examples of
K\"ahler--Berwald metrics. See
\cite{ZhongDeRham2023,CaoGeZhong2024,XZ} for these
constructions and related results.
This raises a natural question. Does there exist a non-Berwald and strongly pseudoconvex
K\"ahler--Finsler metric?
We answer this question in the following theorem.

\begin{theorem}\label{thm:main}
Every smooth strongly pseudoconvex K\"ahler--Finsler metric
is K\"ahler--Berwald.
\end{theorem}

We prove Theorem~\ref{thm:main} in Section~\ref{sec:berwald-rigidity}.
Ge and Zhou \cite{GeZhou2026} independently obtained the same result.
Aikou \cite{Aikou1995} used
averaging to construct a Hermitian metric with the same connection
as a smooth strongly pseudoconvex complex Berwald metric. In the K\"ahler--Berwald case,  we have the
following consequence.

\begin{theorem}[see Theorem~\ref{thm:compatible-metric}]\label{thm:intro-compatible}
Let $F$ be a strongly pseudoconvex K\"ahler--Berwald metric
on $M$. Then there is a K\"ahler metric $h$ whose Chern
connection is the complex Rund connection of $F$.
\end{theorem}

We call such a metric $h$ compatible with $F$ and write
$\nabla$ for their common connection. We also construct a
canonical compatible metric in this paper. Write $G_p=F^2(p,\cdot)$
and let $g_{p,v}$ be its vertical Levi form at $v\ne0$.
Let $\mathbb P_p=\mathbb P(T_p^{1,0}M)$
be the space of complex lines in $T_p^{1,0}M$, and let $[v]$
denote the line spanned by $v\ne0$. The fiber form
$$\sqrt{-1}\,\partial_v\bar\partial_v\log G_p$$
descends to a K\"ahler form $\omega_{F,p}$ on $\mathbb P_p$.
For $u,w\in T_p^{1,0}M$, we set
\[
d\mu_{F,p}
=\frac{\omega_{F,p}^{n-1}}
       {\int_{\mathbb P_p}\omega_{F,p}^{n-1}},
\qquad
h_p^{\mathrm{can}}(u,w)
=\int_{\mathbb P_p}g_{p,v}(u,w)\,d\mu_{F,p}([v]).
\]
Since $g_{p,\lambda v}=g_{p,v}$ for $\lambda\in\mathbb C^*$,
the integrand depends only on $[v]$.
We will show that
$$\nabla h^{\mathrm{can}}=0$$ for a complex Berwald metric.
Moreover,  we will prove  that $h^{\mathrm{can}}$
is a K\"ahler metric if $F$ is a K\"ahler--Finsler metric (see Proposition~\ref{prop:canonical-parallel}).

\smallskip
\noindent\textbf{Comparison of Kobayashi curvatures.}
Let $F$ be complex Berwald and let $h$ be a compatible
Hermitian metric. Let $R^\nabla$ denote the curvature of their common connection
$\nabla$.  Fix $p\in M$ and nonzero $v,\xi\in T_p^{1,0}M$.
We set  $G(v)=G_p(v)$ and
$h(v,w)=h_p(v,w)$ on the fixed fiber $T^{1,0}_p M$.
We also set
\[
\mathscr R_\xi=R^\nabla(\xi,\bar\xi),\qquad
\Phi_F(v;\xi)=\frac{\partial_vG(\mathscr R_\xi v)}{G(v)},
\qquad
\Phi_h(v;\xi)=\frac{h(\mathscr R_\xi v,v)}{h(v,v)}.
\]
Here $\mathscr R_\xi$ acts on $T_p^{1,0}M$ and $\Phi_h(v;\xi)$
is the Kobayashi curvature of $h$. We fix $\xi$ and vary $v$
to compare the two curvatures. We use the fact that
$\mathscr R_\xi$ is self-adjoint with respect to $h$.

\begin{theorem}[see Theorem~\ref{th:spectral}]\label{intro:kobayashi}
Let $F$ be a smooth strongly pseudoconvex complex Berwald metric
on $M$, and let $h$ be any compatible Hermitian metric.
We fix $p\in M$ and $0\ne\xi\in T_p^{1,0}M$.
Let $\lambda_{\min}(\xi)$ and $\lambda_{\max}(\xi)$
be the smallest and largest eigenvalues of
$\mathscr R_\xi$, respectively. Then
for every $v\ne0$,
\[
\lambda_{\min}(\xi)
\leq\Phi_F(v;\xi)
\leq\lambda_{\max}(\xi),
\]
and both bounds are sharp.
In particular,
\[
\{\Phi_F(v;\xi):v\ne0\}
=\{\Phi_h(v;\xi):v\ne0\}=[\lambda_{\min}(\xi),\lambda_{\max}(\xi)].
\]
\end{theorem}

We define $d\mu_{h,p}$ by replacing $G_p(v)$ with $h_p(v,v)$
in the construction of $d\mu_{F,p}$. For fixed $\xi$, both
$\Phi_F(v;\xi)$ and $\Phi_h(v;\xi)$ depend only on $[v]$.
For every continuous function $f\colon\mathbb R\to\mathbb R$,
we also have
\[
\int_{\mathbb P_p} f(\Phi_F(\cdot;\xi))\,d\mu_{F,p}
=
\int_{\mathbb P_p} f(\Phi_h(\cdot;\xi))\,d\mu_{h,p}.
\]
We prove this identity in Theorem~\ref{thm:general-curvature-distribution}.
In the K\"ahler--Berwald case, $\Phi_h(v;\xi)$ has the same
sign as $B_h(v,\xi)$.

\begin{theorem}[see Corollary~\ref{cor:griff}]\label{thm:intro-curvature-signs}
Let $F$ be a strongly pseudoconvex K\"ahler--Finsler metric
and let $h$ be any compatible K\"ahler metric. At every point,
we have
\[
\begin{array}{rcl@{\qquad}rcl}
\Phi_F>0&\Longleftrightarrow&B_h>0,&
\Phi_F\ge0&\Longleftrightarrow&B_h\ge0,\\
\Phi_F<0&\Longleftrightarrow&B_h<0,&
\Phi_F\le0&\Longleftrightarrow&B_h\le0.
\end{array}
\]
Each inequality is required for all nonzero pairs at that point.
\end{theorem}

\smallskip
\noindent\textbf{Hermitian rigidity and the Frankel conjecture.}
We use the parallel transport by the common connection to study $G$.
Using the holonomy of $h$, we will show that a strict curvature
sign forces $G$ to be Hermitian. We write $F^2=c\,h$ to mean
$F^2(p,v)=c\,h_p(v,v)$ for every $p\in M$ and $v\in T_p^{1,0}M$.

\begin{theorem}
\label{thm:kobayashi-rigidity}
Let $(M,F)$ be a connected  strongly pseudoconvex
K\"ahler--Berwald manifold. Suppose that
 Kobayashi curvature $\Phi_F(v;\xi)$ is strictly positive or strictly negative
for all nonzero $v,\xi\in T^{1,0}_p M$  at some $p\in M$.
Then $F$ is induced by a K\"ahler metric.
If $M$ is compact and $\Phi_F>0$ everywhere, then $M$ is
biholomorphic to $\mathbb{CP}^n$.
\end{theorem}

Feng, Liu, and Wan \cite{FengLiuWan2020} proved the projective-space conclusion for
compact strongly pseudoconvex complex Finsler manifolds with
positive Kobayashi curvature. For K\"ahler--Finsler
metrics, we also prove that the metric is Hermitian  by
Theorem~\ref{thm:kobayashi-rigidity}. On $\mathbb{CP}^n$,
we also use the holonomy of a compatible metric to show that every
smooth strongly pseudoconvex K\"ahler--Berwald metric is
Hermitian (see Remark~\ref{rem:projective-metric}).

\begin{theorem}[see Theorem~\ref{thm:orthogonal-kobayashi-rigidity1}]
\label{thm:orthogonal-kobayashi-rigidity}
Let $M$ be a connected complex manifold of dimension $n\geq 2$.
Let $F$ be a smooth strongly pseudoconvex K\"ahler--Berwald
metric on $M$, and let $h$ be a compatible K\"ahler metric.
Fix $p\in M$ and $\varepsilon\in\{1,-1\}$. Then the following
conditions are equivalent.
\begin{enumerate}
\item     $\varepsilon\Phi_F(v;\xi)>0$  for all nonzero vectors $v,\xi\in T_p^{1,0}M$
with $h_p(v,\xi)=0$.

\item  $\varepsilon\Phi_F(v;\xi)>0$  for all nonzero vectors $v,\xi\in T_p^{1,0}M$
with $g_v(v,\xi)=0$.
\item There is a constant $c>0$ such that
$F^2(z,w)=c\,h_z(w,w)$ for all $(z,w)\in T^{1,0}M$, and
$\varepsilon B_h(v,\xi)>0$  for all nonzero vectors $v,\xi\in T_p^{1,0}M$
with $g_v(v,\xi)=0$.
\end{enumerate}
\end{theorem}

If $M$ is compact and connected, $n\ge2$, and the orthogonal
Kobayashi curvature is positive, we apply the theorem of
Feng, Liu, and Wan
\cite{FengLiuWan2017} to conclude that the
manifold is biholomorphic to projective space. If the orthogonal
Kobayashi curvature is nonnegative everywhere and strictly
positive at one point, we obtain the same conclusion by applying
the classification of irreducible factors due to Gu and Zhang
\cite{GuZhang2010}.

We next study constant holomorphic sectional curvature.
See \cite{Aikou1995,AP97,CY,XZ,LiLiQiu2026} for earlier
rigidity results under additional hypotheses. By
Theorem~\ref{thm:main}, we can work with K\"ahler--Berwald
metrics. When the curvature is nonzero, we prove Hermitian
rigidity by a calculation in one tangent fiber.

\begin{theorem}[see Theorem~\ref{thm:hermitian}]\label{intro:constant}
Let $F$ be a strongly pseudoconvex K\"ahler--Berwald metric
with constant holomorphic sectional curvature $\kappa\ne0$.
Then $F$ is induced by a K\"ahler metric of holomorphic
sectional curvature $\kappa$.
\end{theorem}

\smallskip
\noindent\textbf{Comparison of holomorphic sectional curvatures.}
For a compatible K\"ahler metric $h$, we use the normalization
\[
B_h(v,\xi)=\frac{2h(\mathscr R_\xi v,v)}
                 {h(v,v)h(\xi,\xi)},\qquad
K_F(v)=\frac{2\Phi_F(v;v)}{G(v)},\qquad
K_h(v)=B_h(v,v).
\]
Here both arguments of $\Phi_F(v;v)$ vary with $v$.
We use the K\"ahler curvature symmetries to compare
$K_F$ and $K_h$.

\begin{theorem}[see Theorems~\ref{th:sign-transfer} and~\ref{th:strong-convex-signs}]\label{intro:sectional}
Let $F$ be a smooth strongly pseudoconvex K\"ahler--Berwald
metric and let $h$ be any compatible K\"ahler metric.
Fix $p\in M$.
\begin{enumerate}
\item[(i)] If $K_F$ is positive, nonnegative, negative, or
nonpositive  at $p$, then $K_h$
has the same sign property at $p$.
\item[(ii)] If the real fiber Hessian of $G=F^2$ is positive
semidefinite on $T_p^{1,0}M\setminus\{0\}$, all four
converse implications in \textup{(i)} hold.
\end{enumerate}
\end{theorem}
In particular,
we have
$$
K_F=0\quad\Longrightarrow\quad K_h=0.
$$
Hence, we can prove the following theorem.
\begin{theorem}\label{th:flat1}
Let $(M,F)$ be a complete simply connected strongly pseudoconvex K\"ahler--Finsler manifold
 with  constant holomorphic sectional curvature $K_F\equiv\kappa$.
\begin{enumerate}
\item If $\kappa>0$, then $(M,F)$ is holomorphically
isometric to $(\mathbb{CP}^n, h_{\mathbb{CP}^n})$ with the  metric
\[
h_{\mathbb{CP}^n}(z,v)
=\frac{4}{\kappa}
\frac{(1+|z|^2)|v|^2-
|\langle v,z\rangle|^2}
{(1+|z|^2)^2}.
\]

\item If $\kappa<0$, then $(M,F)$ is holomorphically
isometric to $(\mathbb B^n,h_{\mathbb B^n})$ with the
metric
\[
h_{\mathbb B^n}(z,v)
=-\frac{4}{\kappa}
\frac{(1-|z|^2)|v|^2+
|\langle v,z\rangle|^2}
{(1-|z|^2)^2}.
\]

\item If $\kappa=0$, then $(M,F)$ is holomorphically isometric
to $(\mathbb C^n,F_0)$, where $F_0$ is a strongly
pseudoconvex complex Minkowski metric.
\end{enumerate}
\end{theorem}

Ge and Zhou \cite{GeZhou2026} independently obtained the same classification
using a different method.
We now apply the comparison of holomorphic sectional curvatures
to compact K\"ahler--Finsler manifolds.

\begin{theorem}\label{thm:intro-positive-sectional}
A compact connected strongly pseudoconvex K\"ahler--Finsler
manifold with positive holomorphic sectional curvature is
projective and rationally connected.
\end{theorem}

We write $K_M$ for the canonical bundle of $M$.

\begin{theorem}\label{thm:intro-negative-sectional}
Let $M$ be a compact strongly pseudoconvex K\"ahler--Finsler
manifold. If its holomorphic sectional curvature is
nonpositive, then the canonical bundle $K_M$ is nef.
If the curvature is negative, then $K_M$ is ample.
\end{theorem}

\smallskip
\noindent\textbf{ K\"ahler--Berwald manifolds with nonnegative Kobayashi curvature.}
Let $(M,F)$ be a compact connected strongly pseudoconvex
K\"ahler--Finsler manifold with nonnegative Kobayashi curvature.
Choose a compatible K\"ahler metric $h$. By
Theorem~\ref{thm:intro-curvature-signs}, $h$ has nonnegative
holomorphic bisectional curvature. Let
$\pi_M\colon\widetilde M\to M$ be the universal covering map and
put $\widetilde h=\pi_M^*h$. By Mok's theorem (\cite{Mok1988}),
there is a holomorphic isometry
\[
I\colon(\widetilde M,\widetilde h)
\longrightarrow(M_{\mathrm{prod}},h_{\mathrm{prod}}),
\]
where
\[
\begin{aligned}
M_{\mathrm{prod}}
&=\mathbb C^k\times\prod_{\alpha=1}^{m}\mathbb{CP}^{n_\alpha}
              \times\prod_{\beta=1}^{\ell}S_\beta, ~~~ h_{\mathrm{prod}}
=h_0\oplus\bigoplus_{\alpha=1}^{m}h_\alpha
     \oplus\bigoplus_{\beta=1}^{\ell}h'_\beta.
\end{aligned}
\]
Here $h_0$ is a flat metric, each $h_\alpha$ has nonnegative holomorphic
bisectional curvature, and each $(S_\beta,h'_\beta)$ is an
irreducible compact Hermitian symmetric space of rank $d_\beta\ge2$.

For $0\ne v\in T_y^{1,0}M_{\mathrm{prod}}$, write
$v=(v_0,(v_\alpha)_\alpha,(w_\beta)_\beta)$ and put
$s=s_y(v)=h_{\mathrm{prod},y}(v,v)$. In a fixed parallel unitary frame
on the flat factor, we regard $v_0$ as a column vector. Set
\[
B_0=\frac{v_0v_0^*}{s},
\qquad
b=(b_\alpha)_{\alpha=1}^m,\qquad
b_\alpha=\frac{h_\alpha(v_\alpha,v_\alpha)}{s}.
\]
Let $\lambda_{\beta,\nu}$ be the squared spectral coefficients of
$w_\beta/\sqrt{s}$ in an $h'_\beta$-orthonormalized Jordan frame.
Set
\[
Z=(Z_{\beta,j})_{\beta,j},
\qquad
Z_{\beta,j}=\sum_{\nu=1}^{d_\beta}\lambda_{\beta,\nu}^{\,j},
\qquad 1\le\beta\le\ell,\quad 1\le j\le d_\beta.
\]

We define
\[
\Pi_y \colon T_y^{1,0}M_{\mathrm{prod}}\setminus\{0\}
\longrightarrow\mathbb R^N,\qquad
\Pi_y(v)=(B_0,b,Z),\qquad N=k^2+m+\sum_{\beta=1}^{\ell}d_\beta.
\]
Here we use the notation
\[
(B_0,b,Z):=
\left(
  \bigl((B_0)_{a\bar a}\bigr)_{a=1}^{k},
  \bigl(\operatorname{Re}((B_0)_{a\bar b}),
        \operatorname{Im}((B_0)_{a\bar b})\bigr)_{1\le a<b\le k},
  (b_\alpha)_{\alpha=1}^{m},
  (Z_{\beta,j})_{\beta,j}
\right)\in\mathbb R^N.
\]
Fix $q\in M_{\mathrm{prod}}$ and put $V=T_q^{1,0}M_{\mathrm{prod}}$.
We set
\[
\Sigma_M=\{v\in V:s_q(v)=1\},
\qquad
\mathcal E_M=\Pi_q(\Sigma_M).
\]
Since $\Pi_q(\lambda v)=\Pi_q(v)$ for every
$\lambda\in\mathbb C^*$, we have
$\Pi_q(V\setminus\{0\})=\mathcal E_M$.
Since the parallel transport preserves the coordinates in $\Pi_y$,
we have
\[
\Pi_y\bigl(T_y^{1,0}M_{\mathrm{prod}}\setminus\{0\}\bigr)
=\mathcal E_M
\qquad\text{for every }y\in M_{\mathrm{prod}}.
\]

A function on $\mathcal E_M$ is smooth if it extends smoothly
to an open neighborhood of $\mathcal E_M$ in $\mathbb R^N$.
For a positive smooth function $\varphi$ on $\mathcal E_M$, set
\[
F_\varphi^2(y,v)=s_y(v)\varphi(\Pi_y(v))
\quad(v\ne0),\qquad F_\varphi(y,0)=0.
\]
We consider those $\varphi$ for which the vertical Levi form
of $F_\varphi^2$ is positive definite away from zero in one
fiber. By the parallel transport, the same condition holds in
every fiber.

\begin{theorem}[= Theorem~\ref{thm:finsler-mok-uniformization}]
\label{intro:mok}
Let $\widetilde F$ be a strongly pseudoconvex K\"ahler--Berwald
metric on $\widetilde M$ compatible with $\widetilde h$.
Then there is a unique positive smooth function $\varphi$ on
$\mathcal E_M$ such that
\[
I\colon(\widetilde M,\widetilde F)
\longrightarrow(M_{\mathrm{prod}},F_\varphi)
\]
is a holomorphic isometry.
\end{theorem}
We may take $h=h^{\mathrm{can}}$ as the compatible K\"ahler metric.

\smallskip
\noindent\textbf{Constructions of K\"ahler--Berwald metrics.}
Let $h$ be a K\"ahler metric on a connected manifold $M$
and fix $p\in M$. In Section~\ref{sec:holonomy-constructions},
we take a strongly pseudoconvex complex Minkowski metric
$\sqrt{G_p}$ on $T_p^{1,0}M$ such that
\[
G_p(Av)=G_p(v),\qquad A\in\Hol_p(h),
\]
where $\Hol_p(h)$ is the full holonomy group of $h$ at $p$.
For any piecewise smooth path $\gamma$ from $p$ to $z$, we set
\[
F^2(z,v)=G_p(P_\gamma^{-1}v),
\]
where $P_\gamma$ is the parallel transport along $\gamma$ with
respect to $h$. By holonomy invariance, this formula is
independent of $\gamma$. Every strongly pseudoconvex
K\"ahler--Berwald metric compatible with $h$ is obtained in
this way (see Theorem~\ref{thm:holonomy-minkowski-correspondence}).

In Section~\ref{sec:holonomy-classification}, we use the same
construction on the products in Mok's theorem  to classify
the lifted metrics of compact K\"ahler--Finsler manifolds with
nonnegative Kobayashi curvature.

Let $M=M_1\times\cdots\times M_r$, where $r\ge2$ and each
$(M_j,h_j)$ is a positive-dimensional K\"ahler manifold.
For a nonzero tangent vector $v=(v_1,\ldots,v_r)$, we put
\[
s_j=h_j(v_j,v_j),\qquad
s=\sum_{j=1}^r s_j,\qquad
X=\frac{\sum_{j=1}^r s_j^2}{s^2}.
\]
Then $s$ is the squared length of $v$ for the product metric,
and $1/r\le X\le1$. For a smooth positive function $f$ on a
neighborhood of $[1/r,1]$, we set
\[
F^2(z,v)=s f(X)\quad(v\ne0),\qquad F(z,0)=0.
\]
The parallel transport for the product metric preserves each $s_j$
and hence preserves $F^2$.

Set $q=-f'/f$. Suppose that $q\ge0$ on $[1/r,1]$ and that,
for each $t\in[1/r,1)$, at least one of the following
conditions holds.
\[
\begin{aligned}
\textup{(A)}\quad &q(t)+4t(1-t)\max\{q'(t),0\}<1,\\
\textup{(B)}\quad &2(1-t)q(t)<1,\qquad (1-t)q'(t)\le q(t).
\end{aligned}
\]
Then $F$ is a strongly pseudoconvex K\"ahler--Berwald metric
compatible with the product metric. It is complete if the
product metric is complete, and it is nonconvex if
$q(1/2)>1/2$ (see Proposition~\ref{prop:product-profiles}).
The following functions satisfy the indicated conditions.
\[
\begin{array}{c|l|c|c}
f(t) & \text{Parameter range} & q(1/2) & \text{Condition} \\ \hline
e^{-bt}
& \frac12<b<1
& b
& \textup{(A)} \\[3pt]
(1+ct)^{-\beta}
& c,\beta>0,\quad \dfrac{1+c/2}{2}<\beta c<1
& \dfrac{\beta c}{1+c/2}
& \textup{(A)} \\[6pt]
e^{-bt-dt^2}
& b>\frac12,\quad d>0,\quad b+4d<1
& b+d
& \textup{(A)} \\[3pt]
(1-at)^\alpha
& 0<a<1,\quad 1-a/2<2\alpha a<1
& \dfrac{\alpha a}{1-a/2}
& \textup{(B)}
\end{array}
\]

Using these functions, we obtain explicit nonconvex
K\"ahler--Berwald metrics with positive holomorphic sectional
curvature on products of projective spaces and negative
holomorphic sectional curvature on products of unit discs
(see Examples~\ref{ex:positive-projective-product}
and~\ref{ex:nonpositive-hyperbolic-product}). On a product of
complex Euclidean spaces, we also obtain a nonconvex complex
Minkowski metric whose holomorphic sectional and Kobayashi
curvatures are both zero (see Example~\ref{ex:compact-flat-product}).

We organize the paper as follows. In Section~\ref{sec:preliminaries},
we recall the basic definitions and formulas. In
Section~\ref{sec:berwald-rigidity}, we prove Berwald rigidity of K\"{a}hler--Finsler metrics.
In Section~\ref{sec:curvature}, we study K\"{a}hler--Berwald metrics of
constant holomorphic sectional curvature. In
Section~\ref{sec:metric-curvature0}, we construct compatible
K\"ahler metrics from  K\"{a}hler--Berwald metrics. In Sections~\ref{sec:metric-curvature2}
and~\ref{sec:global-extensions}, we compare the Kobayashi
and holomorphic sectional curvatures of $F$ with those of
a compatible K\"ahler metric and give applications. In
Section~\ref{sec:holonomy-constructions}, we construct K\"ahler--Berwald metrics and give explicit
examples.  Finally,   in Section~\ref{sec:holonomy-classification},
we study K\"{a}hler--Berwald manifolds with nonnegative Kobayashi curvature.

\section{Preliminaries}
\label{sec:preliminaries}
Let \(M\) be a complex manifold of dimension \(n\), and let
\[
\pi:T^{1,0}M\longrightarrow M
\]
be the natural projection. Let \((z^1,\ldots,z^n)\) be a local holomorphic coordinate system on \(M\). Then
\[
(z,v)=(z^1,\ldots,z^n,v^1,\ldots,v^n)
\]
is a local coordinate system on \(T^{1,0}M\), where
\[
v=v^i\frac{\partial}{\partial z^i}.
\]

\begin{definition}[\cite{AP}]\label{def:finsler}
A continuous function \(F:T^{1,0}M\to[0,\infty)\) is called a
{strongly pseudoconvex complex Finsler metric} if it satisfies the following conditions:
\begin{enumerate}
\item[(i)] \(G=F^2\) is smooth on \(\tb\);

\item[(ii)] \(F(z,v)>0\) for \(v\ne0\), and \(F(z,0)=0\);

\item[(iii)] \(F(z,\lambda v)=|\lambda|F(z,v)\) for every
\(\lambda\in\mathbb C\);

\item[(iv)] The Levi matrix
\[
G_{i\bar j}
=\frac{\partial^2G}{\partial v^i\partial\bar v^j}
\]
is positive definite on \(\tb\).
\end{enumerate}
\end{definition}

We use the following notation:
\[
\partial_j=\frac{\partial}{\partial z^j},\qquad
\partial_{\bar j}=\frac{\partial}{\partial\bar z^j},\qquad
\vp_j=\frac{\partial}{\partial v^j},\qquad
\vp_{\bar j}=\frac{\partial}{\partial\bar v^j}.
\]
In this paper, indices before a semicolon denote
derivatives with respect to the fiber variables
$v$, while indices after a semicolon denote
derivatives with respect to the base variables
$z$.  For example,
\[
G_a=\vp_aG,\qquad
G_{;i}=\partial_iG,\qquad
G_{\bar a;j}=\partial_j\vp_{\bar a}G.
\]

We set
\begin{equation}\label{eq:hessians}
g_{i\bar j}=G_{i\bar j},\qquad
A_{ij}=G_{ij}.
\end{equation}
By the complex homogeneity of \(G\), we have
\begin{equation}\label{eq:euler}
v^iG_i=G,\qquad
\bar v^jG_{\bar j}=G,\qquad
g_{i\bar j}\bar v^j=G_i,\qquad
g_{i\bar j}v^i=G_{\bar j},\qquad
A_{ij}v^j=0.
\end{equation}

For each $(z,v)\in   \tb$, the matrix
$A=(A_{ij})$ represents a symmetric complex
bilinear form on $T_z^{1,0}M$, while the matrix
$g=(g_{i\bar j})$ represents a positive definite
Hermitian form on $T_z^{1,0}M$.
More precisely, for $u,w\in T_z^{1,0}M$, the
Hermitian form is
\[
g_v(u,w)
=
g_{i\bar j}(z,v)u^i\overline{w^j}.
\]
The nonlinear connection coefficients and the
horizontal vector fields are
\begin{equation}\label{eq:nonlinear}
N^i_j=g^{\bar a i}G_{\bar a;j},\qquad
\delta_j=\partial_j-N^r_j\vp_r,\qquad
\delta_{\bar j}
=\partial_{\bar j}-\overline{N^r_j}\vp_{\bar r}.
\end{equation}
Here we write $(g^{\bar j i})$ for the inverse of the Levi matrix
$(g_{i\bar j})$.
The horizontal Chern--Finsler coefficients are
\begin{equation}\label{eq:Gamma}
\Gamma^i_{jk}=g^{\bar a i}\delta_jg_{k\bar a}.
\end{equation}
Our index convention is that the first lower index of
\(\Gamma^i_{jk}\) is the horizontal differentiation index.

\begin{lemma}[{\cite{AP,Aikou,LiLiQiu2026}}]
\label{lem:basic}
For every smooth strongly pseudoconvex complex Finsler metric,
we have the following identities:
\begin{align}
\vp_kN^i_j&=\Gamma^i_{jk},&
\Gamma^i_{jk}v^k&=N^i_j,
\label{eq:GammaN}\\
G_iN^i_j&=G_{;j},&
\delta_jG&=\delta_{\bar j}G=0,
\label{eq:conserve}\\
\delta_jG_{\bar i}&=0,&
\delta_{\bar j}G_i&=0,
\label{eq:covector}\\
\delta_jG_k&=G_i\Gamma^i_{jk}.
\label{eq:DG}
\end{align}
Moreover,
\[
N^i_j(z,\lambda v)=\lambda N^i_j(z,v),
\qquad \lambda\in\mathbb C^*.
\]
\end{lemma}

Let
\[
\mathcal E
=\left.\pi^*T^{1,0}M\right|_{\tb}
\]
be the pullback bundle over $\tb$.
The Chern--Finsler connection $\tilde \nabla$ on $(\mathcal E,g)$
has connection forms
\[
\tilde \omega^{i}_k
=\Gamma^i_{jk}\,dz^j+C^i_{kr}\theta^r,
\qquad
C^i_{kr}=g^{\bar a i}\vp_r g_{k\bar a},
\qquad
\theta^r=dv^r+N^r_j\,dz^j.
\]
We call the horizontal part of the Chern--Finsler
connection $\widetilde\nabla$ the complex Rund
connection and denote it by $\nabla$.
Its horizontal connection forms are
\[
\omega^{i}_k
=
\Gamma^i_{jk}\,dz^j.
\]
In particular,
\[
\nabla_{\delta_j}\partial_k
=
\Gamma^i_{jk}\partial_i,
\qquad
\nabla_{\delta_{\bar j}}\partial_k=0.
\]
We also use the induced connections on the dual,
conjugate, and tensor bundles.
Since each connection form $\omega^i_k$ is of
type $(1,0)$,
we have
\begin{equation}\label{eq:barA}
(\nabla_{\delta_{\bar k}}A)_{ij}
=\delta_{\bar k}A_{ij}.
\end{equation}

We define the horizontal torsion by
\[
T^i_{jk}=\Gamma^i_{jk}-\Gamma^i_{kj}.
\]
We call $F$ strongly
K\"ahler--Finsler if $T^i_{jk}=0$,
K\"ahler--Finsler if $v^jT^i_{jk}=0$,
and weakly K\"ahler--Finsler if
$G_iv^jT^i_{jk}=0$ (\cite{AP}).

We set
\begin{equation}\label{eq:spray}
S^i=N^i_jv^j.
\end{equation}
Then
\[
S^i(z,\lambda v)=\lambda^2S^i(z,v),
\qquad \lambda\in\mathbb C^*.
\]
Chen and Shen \cite{CS09} proved that every K\"ahler--Finsler
metric is strongly K\"ahler--Finsler.
Thus, if $F$ is K\"ahler--Finsler, we have $T^i_{jk}=0$.
Under this hypothesis, by Lemma~\ref{lem:basic}, we have
\[
\vp_kS^i=2N^i_k,\qquad
\Gamma^i_{jk}=\frac12\vp_j\vp_kS^i,
\]
and
\[
\delta_jG_k=\delta_kG_j,\qquad
\delta_jg_{k\bar\ell}
=\delta_kg_{j\bar\ell}.
\]

\begin{definition}[\cite{Aikou}]
\label{def:Berwald}

A complex Finsler metric $F$ is called a
\emph{complex Berwald metric} if, in every
holomorphic chart,
\[
\Gamma^i_{jk}(z,v)=a^i_{jk}(z),
\]
where $a^i_{jk}$ are smooth functions of $z$.
If a complex Berwald metric is also
K\"ahler--Finsler, it is called a
\emph{K\"ahler--Berwald metric}.

\end{definition}

For a complex Berwald metric the complex Rund connection descends
to a connection on $T^{1,0}M$, still denoted by $\nabla$, with
\[
\nabla_{\partial_j}\partial_k=a^i_{jk}\partial_i,\qquad
\nabla_{\partial_{\bar j}}\partial_k=0.
\]
Throughout the paper, completeness means completeness
with respect to the length distance
\[
d_F(p,q)
=
\inf_\gamma\int_a^b F(\dot\gamma(t))\,dt,
\]
where $\gamma:[a,b]\to M$ runs over all piecewise
$C^1$ real paths from $p$ to $q$, and
\[
\dot\gamma(t)
=
\dot\gamma^i(t)\frac{\partial}{\partial z^i}
\in T_{\gamma(t)}^{1,0}M
\]
denotes the $(1,0)$-part of the tangent vector
to $\gamma$ at $t$. For a Hermitian metric $h$, we write $d_h$
for the length distance of $F_h(v)=\sqrt{h(v,v)}$. A
holomorphic isometry of Finsler manifolds is a biholomorphism
whose differential preserves the Finsler metrics.

We set
\[
\chi=v^j\delta_j,\qquad
\bar\chi=\bar v^j\delta_{\bar j}.
\]
These are globally defined horizontal radial vector fields.

Since $S^i=N^i_jv^j$, we have
\[
\chi=v^i\partial_i-S^i\vp_i.
\]
We also set
\begin{equation}\label{eq:Bdef}
B^i_{\bar\ell}=\vp_{\bar\ell}S^i.
\end{equation}
For $u,w\in T_z^{1,0}M$, we write
\[
\begin{aligned}
\bigl((A\circ B)(\bar w)\bigr)(u)
&=A(u,B(\bar w))\\
&=A_{ij}B^j_{\bar\ell}
u^i\overline{w^\ell}.
\end{aligned}
\]

\begin{lemma}\label{lem:tensors}
Let \(F\) be a strongly pseudoconvex complex
Finsler metric. Then
\[
\begin{aligned}
A&\in\Gamma(\operatorname{Sym}^2\E^*), \qquad
g\in\Gamma(\E^*\otimes\overline{\E}^{\,*}),\\
B&\in\Gamma(
\operatorname{Hom}(\overline{\E},\E)),\qquad
A\circ B\in\Gamma(
\operatorname{Hom}(\overline{\E},\E^*)).
\end{aligned}
\]
Here $\mathcal E^*$ denotes the dual bundle of
$\mathcal E$, and $\operatorname{Sym}^2\mathcal E^*$
denotes the bundle of symmetric complex bilinear
forms on $\mathcal E$.
\end{lemma}

\begin{proof}
We use $w=f(z)$, $J^a_i=\partial_i f^a$, $K=J^{-1}$ and
$\eta^a=J^a_iv^i$. Since $\chi$ is global, we have
\[
-S'^a=\chi(\eta^a)=\partial_j\partial_k f^a\,v^jv^k-J^a_i S^i .
\]
Hence
\begin{equation}\label{eq:Strans}
S'^a=J^a_i S^i-\partial_j\partial_k f^a\,v^jv^k.
\end{equation}
The last term is holomorphic in the fiber. By
$\partial_{\bar\eta^b}=\overline{K^\ell_b}\partial_{\bar v^\ell}$,
we get
\begin{equation}\label{eq:Btrans}
B'^a_{\bar b}=J^a_i B^i_{\bar\ell}\overline{K^\ell_b},
\qquad B'=JB\,\overline J^{-1}.
\end{equation}
By the fiber chain rule for $G$, we also have
\[
\begin{aligned}
A'_{ab}&=K^i_aK^j_b A_{ij},&
g'_{a\bar b}&=K^i_a\overline{K^j_b}\,g_{i\bar j},\\
A'B'&=K^{\mathsf T}AK\,JB\overline K
     =K^{\mathsf T}(AB)\overline K .
\end{aligned}
\]
These are the required tensor laws.
\end{proof}

In particular, the identity \(A\circ B=0\)
is independent of the choice of coordinates.

\begin{lemma}[{\cite{XiaZhong2017, LiLiQiu2026}}]
\label{lem:AB}
If $F$ is a K\"ahler--Finsler metric, then we have
\begin{equation}\label{eq:AB}
A_{ki}B^i_{\bar\ell}=0.
\end{equation}
\end{lemma}

\begin{proof}
By \eqref{eq:conserve}, $G_iS^i=v^j\partial_jG$.
Differentiate in $\bar v^\ell$ and use
$g_{i\bar\ell}N^i_j=G_{\bar\ell;j}$ to get
$G_iB^i_{\bar\ell}=0$. By applying the same calculation to
$G_iN^i_k=\partial_kG$, we obtain $G_i\vp_{\bar\ell}N^i_k=0$.
Since $F$ is K\"ahler--Finsler, we have $\vp_kS^i=2N^i_k$.
By differentiating $G_iB^i_{\bar\ell}=0$ in $v^k$, we obtain
\[
0=A_{ki}B^i_{\bar\ell}+G_i\vp_k\vp_{\bar\ell}S^i
 =A_{ki}B^i_{\bar\ell}+2G_i\vp_{\bar\ell}N^i_k
 =A_{ki}B^i_{\bar\ell}.
\]
\end{proof}

\begin{lemma}\label{lem:evolution}
For every strongly pseudoconvex complex Finsler metric,
we have
\begin{equation}\label{eq:evolution}
(\nabla_{\bar\chi}A)_{ij}
=g_{i\bar a}\overline{B^a_{\bar j}}.
\end{equation}
\end{lemma}

\begin{proof}
By \eqref{eq:covector}, we have
\[
0=\vp_j(\delta_{\bar k}G_i)
 =\delta_{\bar k} A_{ij}-g_{i\bar a}\vp_j\overline{N^a_k}.
\]
Here we use the commutator
$[\vp_j,\delta_{\bar k}]=-(\vp_j\overline{N^a_k})\vp_{\bar a}$.
By \eqref{eq:barA} and $S^a=v^kN^a_k$, we get
\[
(\nabla_{\bar\chi}A)_{ij}
 =\bar v^k\delta_{\bar k} A_{ij}
 =g_{i\bar a}\overline{v^k\vp_{\bar j}N^a_k}
 =g_{i\bar a}\overline{\vp_{\bar j}S^a}
 =g_{i\bar a}\overline{B^a_{\bar j}} .
\]
\end{proof}

\section{Berwald rigidity of K\"ahler--Finsler metrics}
\label{sec:berwald-rigidity}

We first prove a lemma for complex vector bundles.
\begin{lemma}\label{lem:abstract}
Let \(E\to M\) be a smooth complex vector bundle
with a positive definite Hermitian metric \(h\),
and let \(\nabla\) be a complex connection on \(E\).
Suppose
\[
A\in\Gamma(\operatorname{Sym}^2E^*),
\qquad
B\in\Gamma(\operatorname{Hom}(\overline E,E)).
\]
If there exists a section $X$ of $T_{\mathbb C}M$
such that
\begin{equation}\label{eq:abstractassume}
A\circ B=0,\qquad
(\nabla_X A)(u,w)
=h\bigl(u,B(\bar w)\bigr)
\end{equation}
for all \(u,w\in E\), then \(B=0\).
\end{lemma}
\begin{proof}
By the Leibniz rule, we have
\begin{equation}\label{eq:abstractderiv}
0=\nabla_X(A\circ B)=(\nabla_XA)\circ B+A\circ\nabla_XB.
\end{equation}
At a fixed $x$, we take an $h$-orthonormal basis. Write $A$
and $B$ for the matrices of $A_x$ and $B_x$, and set
\[
D=((\nabla_X A)_{ij}),\qquad C=((\nabla_XB)^i_{\bar j}).
\]
For basis vectors $e_i,e_j$, by  the second equation of
\eqref{eq:abstractassume}, we get
$$D_{ij}=h(e_i,B(\bar e_j))=\overline{B^i_{\bar j}}.$$
By \eqref{eq:abstractassume} and \eqref{eq:abstractderiv},
\[
AB=0,\quad D=\overline B,\quad DB+AC=0,\quad
A^{\mathsf T}=A,\quad D^{\mathsf T}=D.
\]
Thus $B^{\mathsf T}=B$, $B^*=\overline B$ and
$B^{\mathsf T}A=(AB)^{\mathsf T}=0$. So,  we have
\[
0=B^{\mathsf T}(DB+AC)=BB^*B,
\]
By multiplication on the left by $B^*$, we get $(B^*B)^2=0$.
Since $B^*B$ is Hermitian and positive semidefinite, $B^*B=0$.
Thus $\|B\xi\|^2=\xi^*B^*B\xi=0$ for all $\xi$, so $B(x)=0$.
We get $B=0$ because $x$ was arbitrary.
\end{proof}

We now apply this lemma to K\"ahler--Finsler
metrics.

\begin{theorem}\label{thm:cone}
Let $F$ be a strongly pseudoconvex K\"ahler--Finsler metric
on $M$. Then
\[
\vp_{\bar\ell}S^i=0
\qquad\text{on } T^{1,0}M\setminus\{0\}.
\]
\end{theorem}
\begin{proof}
We use the complex Rund connection $\nabla$ on $\mathcal E$
and set $h=g$, $X=\bar\chi$ in Lemma~\ref{lem:abstract}.
By Lemmas~\ref{lem:AB} and~\ref{lem:evolution}, we have
$A\circ B=0$ and
\[
(\nabla_{\bar\chi}A)(u,w)
 =g_{i\bar a}\overline{B^a_{\bar j}}u^i w^j
 =g\bigl(u,B(\bar w)\bigr).
\]
By Lemma~\ref{lem:abstract}, $B=0$. By \eqref{eq:Bdef}, we get
$\vp_{\bar\ell}S^i=0$.
\end{proof}

\begin{proposition}\label{prop:allfibers}

Let $F$ be a K\"ahler--Finsler metric.
The following conditions are equivalent:

\begin{enumerate}
\item $B^i_{\bar\ell}=0$;

\item In every holomorphic chart,
\[
S^i=a^i_{jk}(z)v^jv^k,
\qquad a^i_{jk}=a^i_{kj},
\]
where $a^i_{jk}$ are smooth functions of $z$;

\item In every holomorphic chart,
\[
\Gamma^i_{jk}(z,v)=a^i_{jk}(z),
\]
where $a^i_{jk}$ are smooth functions of $z$.
\end{enumerate}

\end{proposition}

\begin{proof}
$(1)\Rightarrow(3)$. By the K\"ahler--Finsler condition,
\[
\Gamma^i_{jk}=\tfrac12\vp_j\vp_k S^i,\qquad
\vp_{\bar\ell}\Gamma^i_{jk}=\tfrac12\vp_j\vp_k B^i_{\bar\ell}=0.
\]
Thus at each fixed $z$, the coefficients are holomorphic on
$\mathbb C^n\setminus\{0\}$. By differentiating
$N^i_j(z,\lambda v)=\lambda N^i_j(z,v)$ with respect to $v^k$,
we obtain
\[
\lambda\Gamma^i_{jk}(z,\lambda v)=\lambda\Gamma^i_{jk}(z,v)
\qquad(\lambda\ne0).
\]
Thus each coefficient descends to a holomorphic function on
$\mathbb{CP}^{n-1}$. It is constant by compactness when
$n\ge2$, and when $n=1$ the projective space is a point.
For a fixed nonzero vector $v_*$ in the chart, we can set
$a^i_{jk}(z)=\Gamma^i_{jk}(z,v_*)$. This expression shows
smoothness in $z$.

$(3)\Rightarrow(2)$. By \eqref{eq:GammaN}, we have
\[
N^i_j=a^i_{jk}v^k,\qquad S^i=a^i_{jk}v^jv^k,\qquad
a^i_{jk}=a^i_{kj}.
\]
The last identity follows from the K\"ahler--Finsler condition.

$(2)\Rightarrow(1)$. By \eqref{eq:Bdef}, we have
$B^i_{\bar\ell}=\vp_{\bar\ell}(a^i_{jk}v^jv^k)=0$.
\end{proof}

\begin{proof}[Proof of Theorem~\ref{thm:main}]
By Theorem~\ref{thm:cone}, we have $B=0$. It follows from
Proposition~\ref{prop:allfibers} that the horizontal coefficients
are independent of $v$. Hence, $F$ is K\"{a}hler-Berwald.
\end{proof}

\begin{corollary}\label{cor:parallel}
Let $F$ be a smooth strongly pseudoconvex complex Berwald metric
on $M$, with $\Gamma^i_{jk}=a^i_{jk}(z)$. Then the induced connection
$\nabla$ on $T^{1,0}M$ has complex-linear parallel transport preserving $F$ and
$$\nabla^{0,1}=\bar\partial.$$
\end{corollary}

\begin{proof}
Let $v(t)$ be parallel along a piecewise $C^1$ curve $\gamma(t)=z(t)$.
By the formula after Definition~\ref{def:Berwald},
$\nabla^{0,1}=\bar\partial$ and
\[
\dot v^i=-a^i_{jk}\dot z^jv^k=-N^i_j\dot z^j.
\]
The first equation is complex linear. By \eqref{eq:conserve},
\[
\begin{aligned}
\frac{\dd}{\dd t}G(z(t),v(t))
&=G_{;j}\dot z^j+G_{;\bar j}\dot{\bar z}^{\,j}
  +G_i\dot v^i+G_{\bar i}\dot{\bar v}^{\,i}\\
&=(G_{;j}-G_iN^i_j)\dot z^j
 +(G_{;\bar j}-G_{\bar i}\overline{N^i_j})\dot{\bar z}^{\,j}
 =0.
\end{aligned}
\]
This calculation holds on each smooth segment for nonzero
initial data, since the transport maps are invertible.
For zero initial data, the parallel field is identically zero.
Thus the parallel transport preserves $G$ and hence $F$.
\end{proof}

\section{K\"ahler--Finsler metrics with constant holomorphic sectional curvature}
\label{sec:curvature}

We now study K\"ahler--Finsler metrics with constant
holomorphic sectional curvature.
By Theorem~\ref{thm:main}, every strongly
pseudoconvex K\"ahler--Finsler metric is
K\"ahler--Berwald.
In this section, we prove that every strongly
pseudoconvex K\"ahler--Berwald metric with nonzero
constant holomorphic sectional curvature is Hermitian.
For the zero-curvature case, we will prove in a later
section that $F$ is locally Minkowski.

Throughout this section, we assume that $F$ is a
strongly pseudoconvex K\"ahler--Berwald metric
on $M$.
We use the following notation.
\begin{equation}\label{eq:baseGamma}
\Gamma^i_{jk}(z,v)=a^i_{jk}(z),\qquad
a^i_{jk}=a^i_{kj},\qquad
N^i_j=a^i_{jk}v^k.
\end{equation}
As in the previous section, the coefficients
$a^i_{jk}$ define  a complex connection on $T^{1,0}M$.
We use the following curvature convention:
\begin{equation}\label{eq:basecurv}
R^i{}_{aj\bar k}
=-\partial_{\bar k}a^i_{ja},
\qquad
P^i=R^i{}_{aj\bar k}v^av^j\bar v^k.
\end{equation}
Since $a^i_{ja}=a^i_{aj}$, we have
\begin{equation}\label{eq:Rsyma}
R^i{}_{aj\bar k}=R^i{}_{ja\bar k}.
\end{equation}
Thus   $P^i$ is a polynomial of bidegree $(2,1)$
in the fiber variables $(v,\bar v)$.
By the formula for holomorphic sectional curvature
in \cite{AP97}, we have
\begin{equation}\label{eq:HSC}
K_F(z,v)=\frac{2G_iP^i}{G^2}.
\end{equation}

\begin{lemma}[{\cite{LiLiQiu2026}}]
\label{lem:rhermitian}
Let $F$ be a smooth strongly pseudoconvex complex Berwald metric.
Then the matrix
\[
r_{j\bar k}=G_iR^i{}_{aj\bar k}v^a
\]
is Hermitian and satisfies
\begin{equation}\label{eq:rformula}
r_{j\bar k}
=g_{i\bar b}N^i_j\overline{N^b_k}
-G_{;j\bar k}.
\end{equation}
\end{lemma}
\begin{proof}
By
\eqref{eq:conserve} and \eqref{eq:covector},  we have
\[
G_{;j\bar k}  =\partial_{\bar k}(G_iN^i_j)
  =g_{i\bar b}\overline{N^b_k}N^i_j+G_i\partial_{\bar k}N^i_j.
\]
Since $F$ is  a complex Berwald metric,   it follows from   \eqref{eq:baseGamma} and
\eqref{eq:basecurv} that
$$\partial_{\bar k}N^i_j=-R^i{}_{aj\bar k}v^a.$$
So
$$r_{j\bar k}=-G_i\partial_{\bar k}N^i_j=g_{i\bar b}N^i_j\overline{N^b_k}  -G_{;j\bar k}.$$
Both
$G_{;j\bar k}$ and $g_{i\bar b}N^i_j\overline{N^b_k}$ are
Hermitian matrices. Thus $(r_{j\bar k})$ is Hermitian.
\end{proof}

We assume $K_F\equiv 2c$
with $c\in\mathbb R\setminus\{0\}$. By \eqref{eq:HSC}, this is equivalent to
\begin{equation}\label{eq:scalarcurv}
G_iP^i=c G^2.
\end{equation}
The derivative identity used below also holds at a single
stationary direction of a nonconstant $K_F$.

\begin{lemma}\label{lem:defect}
Let $F$ be strongly pseudoconvex  K\"ahler--Berwald metric.
At a nonzero vector $v$ with $d_vK_F=0$, set
$c=K_F(v)/2$ and $X^i=P^i-cGv^i$. Then
\begin{equation}\label{eq:defect}
2g_{i\bar\ell}X^i=\overline{A_{\ell i}}\,\overline{X^i}.
\end{equation}
\end{lemma}
\begin{proof}
Since the curvature coefficients depend only on $z$, by
\eqref{eq:Rsyma} we have
\[
\begin{aligned}
\vp_\ell P^i
 &=R^i{}_{\ell j\bar k}v^j\bar v^k
   +R^i{}_{a\ell\bar k}v^a\bar v^k
  =2R^i{}_{a\ell\bar k}v^a\bar v^k,\\
\vp_{\bar\ell}P^i&=R^i{}_{aj\bar\ell}v^av^j.
\end{aligned}
\]
We differentiate $G_iP^i=K_FG^2/2$ at the critical vector under consideration.
Since $d_vK_F=0$ and $K_F=2c$ there, we get
\begin{align}
2cGG_\ell
 &=\vp_\ell(G_iP^i)
  =A_{\ell i}P^i+2G_iR^i{}_{a\ell\bar k}v^a\bar v^k
  =A_{\ell i}P^i+2r_{\ell\bar k}\bar v^k,
 \label{eq:scalarhol}\\
2cGG_{\bar\ell}
 &=\vp_{\bar\ell}(G_iP^i)
  =g_{i\bar\ell}P^i+G_iR^i{}_{aj\bar\ell}v^av^j
  =g_{i\bar\ell}P^i+r_{j\bar\ell}v^j .
 \label{eq:scalaranti}
\end{align}
By Lemma~\ref{lem:rhermitian}, $r$ is Hermitian. We subtract the
conjugate of \eqref{eq:scalarhol} from twice \eqref{eq:scalaranti} and obtain
\begin{equation}\label{eq:Pidentity}
2g_{i\bar\ell}P^i-\overline{A_{\ell i}}\,\overline{P^i}
 =2cGG_{\bar\ell}.
\end{equation}
We put $P^i=X^i+cGv^i$. By $g_{i\bar\ell}v^i=G_{\bar\ell}$ and
$A_{\ell i}v^i=0$, we get
\[
2g_{i\bar\ell}X^i-\overline{A_{\ell i}}\,\overline{X^i}
=2cGG_{\bar\ell}-2cGg_{i\bar\ell}v^i
  +cG\overline{A_{\ell i}v^i}=0 .
\]
Thus we obtain \eqref{eq:defect}.
\end{proof}

\begin{lemma}\label{lem:contact}
Let \(V\) be a nonzero finite-dimensional complex vector
space, and let
\[
G:V\setminus\{0\}\longrightarrow(0,\infty)
\]
be a \(C^2\) function satisfying
\[
G(tv)=t^2G(v),\qquad t>0.
\]
Then the real Hessian of \(G\) is positive definite
on some nonempty open subset of \(V\setminus\{0\}\).
\end{lemma}
\begin{proof}
We choose a Hermitian inner product $h$ on $V$, with
$|v|^2=h(v,v)$. Let $v_0$ be a point of minimum on the unit sphere.
By homogeneity, we have
\[
a_0=G(v_0)>0,\qquad G(v)\ge a_0|v|^2 \quad(v\ne0).
\]
We set $\Psi(v)=G(v)-a_0|v|^2$. Then $\Psi\ge0$ and
$\Psi(v_0)=0$. Thus
\[
D_{\mathbb R}^2G(v_0)[w,w]
 =D_{\mathbb R}^2\Psi(v_0)[w,w]+2a_0h(w,w)
 \ge2a_0h(w,w).
\]
By continuity, the real Hessian is positive definite on a
neighborhood of $v_0$.
\end{proof}

\begin{lemma}\label{lem:real-convexity-criterion}
Let $F$ be a smooth strongly pseudoconvex
complex Finsler metric on $M$, and set $G=F^2$.
Write
\[
A_{ij}=\frac{\partial^2G}{\partial v^i\partial v^j},
\qquad
g_{i\bar j}
=\frac{\partial^2G}{\partial v^i\partial\bar v^j}.
\]
For $p\in M$ and $0\ne v\in T_p^{1,0}M$,
the real Hessian of $G$ in the fiber variables
at $(p,v)$ is positive definite if and only if
\begin{equation}\label{eq:strictcomparison}
|A_{ij}(p,v)w^iw^j|
<
g_{i\bar j}(p,v)w^i\bar w^j
\qquad
(0\ne w\in T_p^{1,0}M).
\end{equation}
\end{lemma}
\begin{proof}
We fix $(p,v)$ with $v\ne0$. For $u\in T_p^{1,0}M$, we have
\[
D^2_{\mathbb R}G(p,v)[u,u]
 =2g_v(u,u)+2\operatorname{Re} A_v(u,u).
\]
In particular, for $u=e^{i\theta}w$,  we get
\[
\min_\theta D^2_{\mathbb R}G(p,v)[e^{i\theta}w,e^{i\theta}w]
 =2\bigl(g_v(w,w)-|A_v(w,w)|\bigr).
\]
This proves the equivalence in \eqref{eq:strictcomparison}.
By the same formula, the real Hessian is positive semidefinite
exactly when the non-strict inequality holds.
\end{proof}

\begin{lemma}\label{lem:localradial}
Let $F$ be a smooth strongly pseudoconvex
K\"ahler--Berwald metric on $M$ with constant
holomorphic sectional curvature
\[
K_F\equiv 2c,\qquad c\in\mathbb R\setminus\{0\}.
\]
Set $G=F^2$, and let $P^i$ be defined by
\eqref{eq:basecurv}.
Then, for every $p\in M$, there exists a
nonempty open subset
\[
U\subset T_p^{1,0}M\setminus\{0\}
\]
such that
\begin{equation}\label{eq:localradial}
P^i(v)=cG(v)v^i,
\qquad v\in U.
\end{equation}

\end{lemma}

\begin{proof}
We fix $p$. By Lemmas~\ref{lem:contact} and
\ref{lem:real-convexity-criterion}, there is an open set $U\ne\varnothing$
in the slit fiber $ \tb$ on which $|A_v(w,w)|<g_v(w,w)$ for all $w\ne0$.
By Lemma~\ref{lem:defect}, with $X=P-cGv$, we have
\[
2g_v(X,X)=\overline{A_v(X,X)} .
\]
If $X\ne0$, then $2g_v(X,X)=|A_v(X,X)|<g_v(X,X)$.
This is impossible. Thus $X=0$ on $U$, so $P^i=cGv^i$ there.
\end{proof}

\begin{lemma}\label{lem:poly}
Let \(n\ge2\), and let \(P^1,\ldots,P^n\)
be polynomials in \(v,\bar v\) of bidegree \((2,1)\).
Suppose that
\[
P^iv^j-P^jv^i=0
\]
for all \(i,j\) on a nonempty open subset
of \(\mathbb C^n\). Then there exists a polynomial
\[
q:\mathbb C^n\longrightarrow\mathbb C
\]
in \(v,\bar v\), homogeneous of bidegree \((1,1)\),
such that
\[
P^i(v,\bar v)=v^i q(v,\bar v),
\qquad i=1,\ldots,n.
\]
\end{lemma}

\begin{proof}
We first regard \(v\) and \(\bar v\) as
independent variables. We write
\[
\mathscr P=\mathbb C[v^1,\ldots,v^n,w^1,\ldots,w^n],
\]
where \(w^i\) replaces \(\bar v^i\).
The change of variables $
v=x+iy,  w=x-iy$
is invertible. The identities vanish on a nonempty
open set of real $(x,y)$, so in $\mathscr P$ we have
\[
v^jP^i-v^iP^j=0 \qquad(i,j=1,\ldots,n).
\]

We fix \(i\), and take \(j\ne i\).
We set \(v^i=0\) in this identity.  We get
$v^jP^i|_{v^i=0}=0$.  The polynomial ring in the remaining
variables is an integral domain, and $v^j$ is nonzero there.
Thus $P^i|_{v^i=0}=0$ and $P^i=v^iq_i$ for some $q_i\in\mathscr P$.
We substitute these expressions into the
polynomial identity and get
\[
v^iv^j(q_i-q_j)=0,\qquad q_i=q_j .
\]
We set  $q=q_1$.  Then, we have
\[
P^i=v^iq,\qquad i=1,\ldots,n.
\]
Finally, the bidegree of each nonzero $P^i$ is $(2,1)$,
so $q$ has bidegree $(1,1)$, with the zero polynomial allowed.
\end{proof}

\begin{theorem}[= Theorem~\ref{intro:constant}]\label{thm:hermitian}
Let $F$ be a strongly pseudoconvex K\"ahler--Berwald metric
with constant holomorphic sectional curvature $\kappa\ne0$.
Then $F$ is induced by a K\"ahler metric of holomorphic
sectional curvature $\kappa$.
\end{theorem}
\begin{proof}
Set $c=\kappa/2$. For $n=1$, the result follows from complex
homogeneity and the identity of the Finsler and Hermitian
curvature formulas in this case. We now fix $p$ and assume
$n\ge2$. By the Berwald condition,
\[
\Gamma^i_{jk}=a^i_{jk}(z),\qquad   P^i(v)=R^i{}_{aj\bar k}(p)v^av^j\bar v^k .
\]
By Lemma~\ref{lem:localradial}, $P^i=cGv^i$ on a nonempty open
subset of this fiber. Hence $P^iv^j-P^jv^i=0$ on that set.
By Lemma~\ref{lem:poly}, we get
\[
P^i=v^iq_p,\qquad q_p(v,\bar v)=C_{a\bar b}(p)v^a\bar v^b.
\]
By \eqref{eq:scalarcurv} and \eqref{eq:euler}, we have
$cG^2=G_iP^i=q_pG$. Since $cG\ne0$,
\begin{equation}\label{eq:Gquadratic}
G(p,v)=q_p(v,\bar v)/c=h_{a\bar b}(p)v^a\bar v^b,\qquad
h_{a\bar b}(p)=C_{a\bar b}(p)/c.
\end{equation}
By taking the fiber Levi form, $h_{a\bar b}(p)=g_{a\bar b}(p,v)$
for every $v\ne0$. In each chart we evaluate the right-hand side
at a fixed nonzero coordinate vector $v_*$. So $(h_{a\bar b})$
is a smooth positive definite Hermitian matrix. Since $g=h$ is
independent of $v$,
the horizontal Chern--Finsler coefficients are the Chern
coefficients of $h$. Therefore $h$ is K\"ahler and
$K_h=K_F=\kappa$.
\end{proof}

\begin{proof}[Proof of Theorem~\ref{th:flat1}]
By Theorem~\ref{thm:main}, $F$ is K\"ahler--Berwald.
If $\kappa\ne0$, then by Theorem~\ref{thm:hermitian}, $F$ is
induced by a complete K\"ahler metric of constant holomorphic
sectional curvature $\kappa$. By the classification of complete
simply connected complex space forms \cite{Lu1966,KN}, we
obtain (1) and (2).

If $\kappa=0$,  we take a compatible K\"ahler metric $h$. By Theorem~\ref{th:flat},
$R^h=0$. At one point $p_0$, compare $G$ and $h$ on the compact
$h$-unit sphere. By the parallel transport, the bounds hold on $M$:
\[
m_0 h_x(v,v)\le G(x,v)\le C_0h_x(v,v),\qquad
\sqrt{m_0}\,d_h\le d_F\le\sqrt{C_0}\,d_h
\]
for constants $0<m_0\le C_0$. Thus $h$ is complete. Since $M$
is simply connected, $(M,h)$ is holomorphically isometric to
flat $\mathbb C^n$. Under this isometry, all fibers are
identified by the parallel transport. By Corollary~\ref{cor:parallel},
$F$ is a fixed strongly pseudoconvex complex Minkowski metric
$F_0$ in these coordinates.
\end{proof}

\section{The Compatible K\"ahler Metric of a K\"ahler--Berwald Metric}
\label{sec:metric-curvature0}

In this section, we recall Aikou's construction of
a compatible Hermitian metric $h$ for a complex
Berwald metric $F$. We then show that $h$ is a
K\"ahler metric when $F$ is a strongly pseudoconvex
K\"ahler--Finsler metric. Moreover, we show that
the pullback of the Chern connection of $h$
coincides with the complex Rund connection of $F$.
Since $h$ is K\"ahler, its Chern and Levi--Civita
connections agree.

We also introduce a canonical Hermitian metric
defined by averaging the fundamental tensor of
$F$ over the projective fibers, and establish its
relation with Aikou's construction.

\subsection{Compatible Hermitian metrics from complex Berwald metrics}
\label{sec:metric-curvature1}

A Hermitian metric $h$ is compatible with a complex Berwald metric
$F$ if its Chern connection is the complex Rund  connection $\nabla$ of
$F$. When $F$ is a K\"ahler--Berwald metric,  such a compatible metric $h$ is a K\"ahler metric  and
$\nabla$ is also its Levi--Civita connection on $T^{1,0}M$.

\begin{theorem}[{\cite{Aikou1995}}]\label{thm:compatible-metric}
Let $F$ be a smooth strongly pseudoconvex complex Berwald metric
on $M$. Then there is a Hermitian metric $h$ on $M$ such that
its Chern connection is the complex Rund  connection of $F$.
\end{theorem}

\begin{proof}
Fix $p_0\in M$ and  a Hermitian norm $|\cdot|_0$ on $T^{1,0}_{p_0}M$. We set
\[
\mathcal I_{p_0}=\{A\in GL(T_{p_0}^{1,0}M): F(p_0,Av)=F(p_0,v)
\text{ for all }v\in T^{1,0}_{p_0}M\}.
\]
By compactness of its
unit sphere and homogeneity, we have
$$m_0|v|_0\le F(p_0,v)\le M_0|v|_0$$
 for some $m_0,M_0>0$.
For $A\in\mathcal I_{p_0}$, we have
\[
\begin{aligned}
m_0|Av|_0 &\le F(p_0,Av)=F(p_0,v)\le M_0|v|_0,\\
m_0|v|_0 &\le F(p_0,v)=F(p_0,Av)\le M_0|Av|_0.
\end{aligned}
\]
It follows that
\[
\frac{m_0}{M_0}|v|_0\le |Av|_0\le \frac{M_0}{m_0}|v|_0.
\]
The upper bound shows that $\mathcal I_{p_0}$ is bounded.
If $A_j\in\mathcal I_{p_0}$ and $A_j\to A$, the lower bound
shows that $A$ is invertible. By continuity, we have
$F(p_0,Av)=F(p_0,v)$ for every $v$, so $A\in\mathcal I_{p_0}$.
Thus $\mathcal I_{p_0}$ is closed and bounded, hence compact.

By Corollary~\ref{cor:parallel}, the holonomy of $\nabla$ at
$p_0$ lies in $\mathcal I_{p_0}$. Using normalized Haar
measure $d\mu$, we set
\[
h_{p_0}(u,w)
 =\int_{\mathcal I_{p_0}}\langle Au,Aw\rangle_0\,d\mu(A).
\]
By right invariance of $d\mu$, $h_{p_0}$ is invariant under
$\mathcal I_{p_0}$.  For a path $\gamma$ from $p_0$ to $q$, we set
\[
h_q(u,w)=h_{p_0}(P_\gamma^{-1}u,P_\gamma^{-1}w).
\]
If $\eta$ is another such path, then
$P_\gamma^{-1}P_\eta\in\mathcal I_{p_0}$, so the two paths
define the same $h_q$. By choosing the paths locally to
depend smoothly on $q$, we see that $h$ is smooth.
By construction, $h$ is positive definite and $\nabla h=0$.

Since $\nabla h=0$ and $\nabla^{0,1}=\bar\partial$,
$\nabla$ is the Chern connection of $h$.  In the K\"ahler--Berwald case, we have
$a^i_{jk}=a^i_{kj}$, so $h$ is K\"ahler.
\end{proof}

We use any compatible metric in the curvature comparisons below.
We denote the curvature of the common connection by $R^\nabla$.
For $\xi\in T_p^{1,0}M$, we set
\[
\mathscr R_\xi:=R^\nabla(\xi,\bar\xi)
\in\operatorname{End}_{\mathbb C}(T_p^{1,0}M).
\]
We now show that $e^{it\mathscr R_\xi}$ preserves $F_p$.

\begin{lemma}\label{lem:curvature-flow}
Let $F$ be a smooth strongly pseudoconvex complex Berwald metric
on $M$. For each $p\in M$ and $\xi\in T_p^{1,0}M$, we have
\begin{equation}\label{eq:unitary}
F_p(e^{it\mathscr R_\xi}v)=F_p(v),
\qquad
v\in T_p^{1,0}M,\quad t\in\mathbb R.
\end{equation}
\end{lemma}

\begin{proof}
We fix $p$ and $\xi$. For $v\ne0$, put
$q(v)=G_i(v)(\mathscr R_\xi v)^i$. By Lemma~\ref{lem:rhermitian},
\[
q(v)=r_{j\bar k}(v)\xi^j\bar\xi^k\in\mathbb R.
\]
For $w(t)=e^{it\mathscr R_\xi}v$, we have
\[
\frac{\dd}{\dd t}G_p(w(t))
 =iq(w(t))-i\overline{q(w(t))}=0 .
\]
Thus $F_p(w(t))=F_p(v)$.  The identity \eqref{eq:unitary}   is true for $v=0$. So we prove the lemma.
\end{proof}

\subsection{The canonical compatible K\"ahler metric}
\label{sec:canonical-compatible}

We    will   construct a canonical compatible K\"ahler metric
by integrating the vertical Hessian of $G$ over
the projective fibers.

Set  $\mathbb P_p=\mathbb P(T_p^{1,0}M)$. We first prove the following lemma.

\begin{lemma}\label{lem:projective-kahler}
The form $\sqrt{-1}\,\partial_v\bar\partial_v\log G_p$ on
$T_p^{1,0} M\setminus\{0\}$ is semipositive with kernel $\mathbb Cv$
at $v$. It descends to a K\"ahler form $\omega_{F,p}$ on $\mathbb P_p$.
\end{lemma}

\begin{proof}
We put $\Omega=\sqrt{-1}\,\partial_v\bar\partial_v\log G_p$.
On the slit fiber $T_p^{1,0} M\setminus\{0\}$, we have
\begin{equation}\label{eq:projective-form}
\Omega=\sqrt{-1}\,Q_{i\bar j}\,dv^i\wedge d\bar v^j,
\qquad
Q_{i\bar j}=\frac{g_{i\bar j}}{G}-\frac{G_iG_{\bar j}}{G^2}.
\end{equation}
By \eqref{eq:euler}, $Q_{i\bar j}v^i=0$ and
$Q_{i\bar j}\bar v^j=0$.
By complex homogeneity,  for every $\lambda\in\mathbb C^*$,
\[
(\rho_\lambda)^*\Omega=\Omega,
\qquad
\rho_\lambda(v)=\lambda v.
\]
Thus $\Omega$ descends to $\mathbb P_p$.
For $\xi\in T_p^{1,0}M$, by the Cauchy--Schwarz inequality for $g_v$,
we have
\[
G^2Q_{i\bar j}\xi^i\bar\xi^j
 =G\,g_v(\xi,\xi)-|g_v(\xi,v)|^2\ge0.
\]
Equality holds precisely when $\xi\in\mathbb Cv$. Hence the
descended form is positive definite. Since $\Omega$ is closed,
$\omega_{F,p}$ is K\"ahler.
\end{proof}

We define the normalized volume measure
\begin{equation}\label{eq:projective-measure}
d\mu_{F,p}
=
\frac{\omega_{F,p}^{n-1}}
{\displaystyle
\int_{\mathbb P_p}\omega_{F,p}^{n-1}}.
\end{equation}
When $n=1$, $\mathbb P_p$ consists of one point,
and we use the convention $\omega_{F,p}^0=1$.

Using the measure $d\mu_{F,p}$,
we define a Hermitian form $h^{\mathrm{can}}_p$
on $T_p^{1,0}M$ by
\begin{equation}\label{eq:canonical-metric}
h^{\mathrm{can}}_p(u,w)
=
\int_{\mathbb P_p}
g_{p,v}(u,w)\,d\mu_{F,p}([v]).
\end{equation}
Since
\[
g_{i\bar j}(p,\lambda v)
=g_{i\bar j}(p,v),
\qquad \lambda\in\mathbb C^*,
\]
the integrand is well-defined on $\mathbb P_p$.

\begin{proposition}\label{prop:canonical-parallel}
For every smooth strongly pseudoconvex complex Finsler metric $F$,
the projective average $h^{\mathrm{can}}$ is a smooth Hermitian
metric. If $F$ is complex Berwald, then $\nabla h^{\mathrm{can}}=0$.
If $F$ is K\"ahler--Berwald, then $h^{\mathrm{can}}$ is a
compatible K\"ahler metric.
\end{proposition}

\begin{proof}
In a local trivialization, we integrate over a fixed compact
projective space. By differentiating under the integral in
\eqref{eq:projective-measure} and \eqref{eq:canonical-metric},
we see that $h^{\mathrm{can}}$ is smooth. For $u\ne0$,
we have $g_{p,v}(u,u)>0$ for every $v\ne0$. Thus
$h^{\mathrm{can}}_p(u,u)>0$.

Now suppose that $F$ is complex Berwald. Let $A=P_\gamma$
be parallel transport along a path from $p$ to $q$.
By Corollary~\ref{cor:parallel}, we have $G(q,Av)=G(p,v)$.
By taking fiber derivatives, we obtain
\begin{equation}\label{eq:canonical-hessian}
g_{q,Av}(Au,Aw)=g_{p,v}(u,w).
\end{equation}
Let $\mathbb P A([v])=[Av]$. Since $A$ is complex linear
and $\log G(q,Av)=\log G(p,v)$, we have
\[
(\mathbb P A)^*\omega_{F,q}=\omega_{F,p}~
\mbox{ and }~
(\mathbb P A)^*d\mu_{F,q}=d\mu_{F,p}.
\]
 By
\eqref{eq:canonical-metric} and \eqref{eq:canonical-hessian},  we get
\[
\begin{aligned}
h^{\mathrm{can}}_q(Au,Aw)
 &=\int_{\mathbb P_q}g_{q,\eta}(Au,Aw)\,d\mu_{F,q}([\eta])\\
 &=\int_{\mathbb P_p}g_{q,Av}(Au,Aw)\,d\mu_{F,p}([v])\\
 &=\int_{\mathbb P_p}g_{p,v}(u,w)\,d\mu_{F,p}([v])
  =h^{\mathrm{can}}_p(u,w).
\end{aligned}
\]
Thus $\nabla h^{\mathrm{can}}=0$. Since
$\nabla^{0,1}=\bar\partial$, $\nabla$ is the Chern connection
of $h^{\mathrm{can}}$. If $F$ is K\"ahler--Berwald, this
connection has zero torsion, so $h^{\mathrm{can}}$ is K\"ahler.
\end{proof}

For $A\in\mathcal I_p$, we have $G(p,Av)=G(p,v)$. By the
same calculation, we get
\[
h^{\mathrm{can}}_p(Au,Aw)=h^{\mathrm{can}}_p(u,w).
\]
Thus the Haar average of $h^{\mathrm{can}}_p$ is
$h^{\mathrm{can}}_p$ itself. By parallel transport, we recover
$h^{\mathrm{can}}$ on the connected component of $p$.

\section{Kobayashi curvature comparison for complex Berwald metrics}
\label{sec:metric-curvature2}

For the curvature comparison, let $F$ be a smooth strongly
pseudoconvex complex Berwald metric on $M$, and let $h$ be any
compatible Hermitian metric. We write $\nabla$ for the common
connection.

With the convention in \cite{Aikou}, we write the Kobayashi
curvatures of $F$ and $h$ as
\begin{equation}\label{eq:kob}
\Phi_F(v;\xi)
=
\frac{G_i(v)(\mathscr R_\xi v)^i}{G(v)}
=
\frac{g_v(\mathscr R_\xi v,v)}{G(v)},
\end{equation}
and
\begin{equation}\label{eq:gr}
\Phi_h(v;\xi)
=
\frac{h(\mathscr R_\xi v,v)}{h(v,v)}.
\end{equation}
For the second formula, we apply the first to the Hermitian square
$h(v,v)$, whose vertical Levi form is $h$.
Both functions are
real-valued by Lemma~\ref{lem:rhermitian} and self-adjointness,
respectively. We say that $F$ has positive Kobayashi curvature
if $\Phi_F(v;\xi)>0$ for every $p\in M$ and all nonzero
$v,\xi\in T_p^{1,0}M$. We define nonnegative, negative, and
nonpositive Kobayashi curvature in the same way.

\begin{theorem}[= Theorem~\ref{intro:kobayashi}]\label{th:spectral}
Let $F$ be a smooth strongly pseudoconvex complex Berwald metric
on $M$, and let $h$ be any compatible Hermitian metric.
We fix $p\in M$ and $0\ne\xi\in T_p^{1,0}M$.
Let $\lambda_{\min}(\xi)$ and $\lambda_{\max}(\xi)$
be the smallest and largest eigenvalues of
$\mathscr R_\xi$, respectively. Then
for every $v\ne0$,
\begin{equation}\label{eq:spectral}
\lambda_{\min}(\xi)
\leq\Phi_F(v;\xi)
\leq\lambda_{\max}(\xi),
\end{equation}
and both bounds are sharp.
In particular,
\begin{equation}\label{eq:spectral-extrema}
\{\Phi_F(v;\xi):v\ne0\}
=\{\Phi_h(v;\xi):v\ne0\}=[\lambda_{\min}(\xi),\lambda_{\max}(\xi)].
\end{equation}
\end{theorem}

\begin{proof}
We write $\mathscr R=\mathscr R_\xi$ and choose an $h$-orthonormal
basis with $\mathscr R e_j=\lambda_j e_j$. For $v=\sum_j a_je_j\ne0$
and $c\in\mathbb R$ put
\[
\mathscr R_c=\mathscr R-cI,\qquad
f_c(\zeta)=\log G_p(e^{\zeta\mathscr R_c}v),\qquad \zeta=s+it.
\]
By \eqref{eq:unitary} and complex homogeneity,
\[
G_p(e^{it\mathscr R_c}w)
 =G_p(e^{-itc}e^{it\mathscr R}w)=G_p(w).
\]
Thus $f_c(s+it)=f_c(s)$. By Lemma~\ref{lem:projective-kahler},
$f_c$ is subharmonic, since $\zeta\mapsto e^{\zeta\mathscr R_c}v$
is holomorphic and nonzero. Hence
\begin{equation}\label{eq:spectral-tangent}
f_c''(s)=4\partial_\zeta\partial_{\bar\zeta}f_c\ge0,\qquad
f_c(s)\ge f_c(0)+s f_c'(0).
\end{equation}
By Euler's identity,
\begin{equation}\label{eq:spectral-derivative}
f_c'(0)=\frac{2\operatorname{Re}\bigl(G_i(v)(\mathscr R_c v)^i\bigr)}{G_p(v)}
       =2(\Phi_F(v;\xi)-c),
\end{equation}
By compactness of the $h$-unit sphere,
\begin{equation}\label{eq:spectral-norm-comparison}
C_0=\max_{h(w,w)=1}G_p(w)<\infty,\qquad G_p(w)\le C_0h(w,w).
\end{equation}
We have
\[
h(e^{s\mathscr R_c}v,e^{s\mathscr R_c}v)
 =\sum_j |a_j|^2e^{2s(\lambda_j-c)}\le h(v,v)
\]
when $s\le0$ and $c=\lambda_{\min}$ or when $s\ge0$ and
$c=\lambda_{\max}$. In each case, $f_c(s)\le\log(C_0h(v,v))$
on the indicated half line. For $c=\lambda_{\min}$, a negative
$f_c'(0)$ would imply $f_c(0)+s f_c'(0)\to+\infty$ as
$s\to-\infty$. For $c=\lambda_{\max}$, a positive $f_c'(0)$
would lead to the same contradiction as $s\to+\infty$.
By \eqref{eq:spectral-tangent}, we get
\[
f'_{\lambda_{\min}}(0)\ge0,\qquad
f'_{\lambda_{\max}}(0)\le0.
\]
By \eqref{eq:spectral-derivative}, we obtain \eqref{eq:spectral}.

For an eigenvector $w\ne0$ with $\mathscr Rw=\lambda w$, we have
\[
\Phi_F(w;\xi)=\lambda\,\frac{G_i(w)w^i}{G_p(w)}=\lambda .
\]
By homogeneity,
\[
G_i(\mu v)=\bar\mu G_i(v),\qquad G_p(\mu v)=|\mu|^2G_p(v),
\qquad \Phi_F(\mu v;\xi)=\Phi_F(v;\xi)
\quad(\mu\ne0).
\]
Thus
$\Phi_F(\cdot;\xi)$ is continuous on
$\mathbb{CP}^{n-1}$ and its image is the full interval. For $v=\sum_j a_je_j\ne0$,  we have
\[
\Phi_h(v;\xi)=\frac{\sum_j\lambda_j |a_j|^2}{\sum_j|a_j|^2}.
\]
It has the same range. So we  prove \eqref{eq:spectral-extrema}.
\end{proof}

\begin{remark}
For fixed $\xi$, we see from Theorem~\ref{th:spectral} that
$\Phi_F(\cdot;\xi)$ and $\Phi_h(\cdot;\xi)$ have the same
range, but they need not agree pointwise.
In particular,
\[
K_F(v)=\frac{2\Phi_F(v;v)}{G(v)},
\qquad
K_h(v)=\frac{2\Phi_h(v;v)}{h(v,v)}.
\]
Here  the two formulas
use different factors $G(v)$ and $h(v,v)$.
Thus $K_F$ and $K_h$ need not have the same
maximum or minimum.
\end{remark}

\begin{corollary}\label{cor:griff}
Let $F$ be a smooth strongly pseudoconvex complex Berwald metric
and let $h$ be any compatible Hermitian metric. For every
$p\in M$ and every fixed nonzero $\xi\in T_p^{1,0}M$, we have
\begin{align*}
&\Phi_F(v;\xi)>0\quad\forall v\ne0
\quad\Longleftrightarrow\quad
\Phi_h(v;\xi)>0\quad\forall v\ne0,\\
&\Phi_F(v;\xi)\ge0\quad\forall v\ne0
\quad\Longleftrightarrow\quad
\Phi_h(v;\xi)\ge0\quad\forall v\ne0.
\end{align*}
The same equivalences hold for negative and nonpositive curvature.
\end{corollary}

\begin{proof}
By Theorem~\ref{th:spectral}, we have
\[
\{\Phi_F(v;\xi):v\ne0\}
=
\{\Phi_h(v;\xi):v\ne0\}.
\]
Thus the two functions have the same sign
properties in all nonzero directions $v$.
\end{proof}

\begin{proof}[Proof of Theorem~\ref{thm:intro-curvature-signs}]

By Theorem~\ref{thm:main}, \(F\) is
K\"ahler--Berwald.  Let $h$  be  a  compatible K\"ahler metric  of $F$. Then
we have
\[
B_h(v,\xi)=\frac{2}{h(\xi,\xi)}\Phi_h(v;\xi).
\]
Since $h(\xi,\xi)>0$ for $\xi\ne0$, we obtain the same
sign conditions for $\Phi_F$ and $B_h$ from
Corollary~\ref{cor:griff}.
\end{proof}

We fix $p$ and $\xi\ne0$ and set $s_h(v)=h_p(v,v)$.
We use $d^c=\frac{\sqrt{-1}}2(\bar\partial-\partial)$, so
$dd^c=\sqrt{-1}\,\partial\bar\partial$.
Let $\omega_{h,p}$ be the projective form of $s_h$ and let
$d\mu_{h,p}$ be its normalized volume as in
\eqref{eq:projective-measure}. The function
$$u([v])=\log(G_p(v)/s_h(v))$$
 is defined on $\mathbb P_p$
because both metrics have the same homogeneity. So we have
$$\omega_{F,p}-\omega_{h,p}=dd^cu.$$

Let $\widetilde X$ and $\widetilde Y$ be the real vector fields
on the slit fiber generated by $e^{it\mathscr R_\xi}$ and
$e^{s\mathscr R_\xi}$, respectively.
At each $v$, we have
\[
\widetilde X_v=i\mathscr R_\xi v,
\qquad
\widetilde Y_v=\mathscr R_\xi v.
\]
Both flows are complex linear.  Thus we get the projected fields
$X,Y$ on $\mathbb P_p$, with $X=JY$.

\begin{lemma}\label{lem:kobayashi-moment-map}
The curvature functions satisfy
\begin{equation}\label{eq:projective-moment-relations}
\iota_X\omega_{F,p}=-d\Phi_F,\qquad
\iota_X\omega_{h,p}=-d\Phi_h,\qquad
\Phi_F-\Phi_h=\tfrac12Y(u)=d^cu(X).
\end{equation}
\end{lemma}

\begin{proof}
On the slit fiber $ \tb$, let $f=\log G_p$. By the derivative calculation
in \eqref{eq:spectral-derivative}, we have
$$\widetilde Y f=2\Phi_F.$$
Since $J\widetilde X=-\widetilde Y$, we have
\[
d^cf(\widetilde X)=-\tfrac12 df(J\widetilde X)=\Phi_F .
\]
By \eqref{eq:unitary}, the holomorphic flow of $\widetilde X$
preserves $f$. By Cartan's formula,
\[
\iota_{\widetilde X}dd^cf
 =\mathcal L_{\widetilde X}d^cf-d\bigl(d^cf(\widetilde X)\bigr)
 =-d\Phi_F .
\]
After descending to $\mathbb P_p$, we have
$\iota_X\omega_{F,p}=-d\Phi_F$. For $f_h=\log s_h$, we have
$\widetilde X f_h=0$ and $\widetilde Y f_h=2\Phi_h$, so by the same calculation we have
$\iota_X\omega_{h,p}=-d\Phi_h$. Finally,
\[
\Phi_F-\Phi_h=\tfrac12Y(u)=d^cu(X).
\]
\end{proof}

\begin{theorem}\label{thm:general-curvature-distribution}
Let $F$ be a smooth strongly pseudoconvex complex Berwald metric
on $M$, and let $h$ be any compatible Hermitian metric. We fix
$p\in M$ and $0\ne\xi\in T_p^{1,0}M$. For every
$\varphi\in C(\mathbb R)$, we have
\begin{equation}\label{eq:general-curvature-distribution}
\int_{\mathbb P_p}\varphi(\Phi_F)\,d\mu_{F,p}
=\int_{\mathbb P_p}\varphi(\Phi_h)\,d\mu_{h,p}.
\end{equation}
\end{theorem}

\begin{proof}
For $n=1$, both curvature values are the only eigenvalue of
$\mathscr R_\xi$. We assume $m=n-1\ge1$ and first take
$\varphi\in C^1(\mathbb R)$.

For $0\le t\le1$, we put
\[
\omega_t=(1-t)\omega_{h,p}+t\omega_{F,p},\qquad
\mu_t=(1-t)\Phi_h+t\Phi_F,\qquad
I(t)=\int_{\mathbb P_p}\varphi(\mu_t)\frac{\omega_t^m}{m!}.
\]
Each $\omega_t$ is closed and positive definite because it is
a convex combination of the two K\"ahler forms. We have
$\omega_t=\omega_{h,p}+t\,dd^cu$.
By \eqref{eq:projective-moment-relations},
\begin{equation}\label{eq:general-moment-variation}
\dot\omega_t=dd^cu,\qquad
\iota_X\omega_t=-d\mu_t,\qquad \dot\mu_t=d^cu(X).
\end{equation}
All coefficients and their $t$ derivatives are continuous on
$[0,1]\times\mathbb P_p$. By compactness, we may differentiate
under the integral. We have
\[
\frac{\dd}{\dd t}\frac{\omega_t^m}{m!}
=dd^cu\wedge\frac{\omega_t^{m-1}}{(m-1)!}.
\]
By Stokes' theorem and $d\omega_t=0$, we have
\[
\int_{\mathbb P_p}
 \dd\left(\varphi(\mu_t)d^cu\wedge\frac{\omega_t^{m-1}}{(m-1)!}\right)
 =0 .
\]
By expanding this derivative, we get
\[
\begin{aligned}
I'(t)
&=\int_{\mathbb P_p}\varphi'(\mu_t)\dot\mu_t\frac{\omega_t^m}{m!}
 +\int_{\mathbb P_p}\varphi(\mu_t)\,dd^cu\wedge
                      \frac{\omega_t^{m-1}}{(m-1)!}\\
&=\int_{\mathbb P_p}\varphi'(\mu_t)
 \left(\dot\mu_t\frac{\omega_t^m}{m!}
             -d\mu_t\wedge d^cu\wedge\frac{\omega_t^{m-1}}{(m-1)!}\right).
\end{aligned}
\]
By \eqref{eq:general-moment-variation}, the second form in the
parentheses is determined by
\[
\iota_X\frac{\omega_t^m}{m!}
=(\iota_X\omega_t)\wedge\frac{\omega_t^{m-1}}{(m-1)!}
=-d\mu_t\wedge\frac{\omega_t^{m-1}}{(m-1)!}.
\]
Hence
\[
d\mu_t\wedge d^cu\wedge\frac{\omega_t^{m-1}}{(m-1)!}
 =d^cu\wedge\iota_X\frac{\omega_t^m}{m!}
 =d^cu(X)\frac{\omega_t^m}{m!}.
\]
For the last equality we use
$\iota_X(d^cu\wedge\omega_t^m)=0$, since the form inside
has degree $2m+1$ on a space of real dimension $2m$.
Since $\dot\mu_t=d^cu(X)$, we have $I'(t)=0$. By $I(0)=I(1)$,
the unnormalized integrals are equal. Taking $\varphi=1$,  we have
\[
\int_{\mathbb P_p}\omega_{F,p}^m
=\int_{\mathbb P_p}\omega_{h,p}^m>0.
\]
We divide by this common volume to obtain
\eqref{eq:general-curvature-distribution} for $C^1$ functions.

By Theorem~\ref{th:spectral}, $\Phi_F$ and $\Phi_h$ have
the same range $J$. Let $\varphi\in C(J)$.
Choose polynomials $\varphi_\nu$ such that
$\|\varphi_\nu-\varphi\|_{C(J)}\to0$.
Hence,  we have
\[
\left|
\int \varphi_\nu(\Phi_F)\,d\mu_{F,p}
-
\int \varphi(\Phi_F)\,d\mu_{F,p}
\right|
\le
\int \bigl|\varphi_\nu(\Phi_F)-\varphi(\Phi_F)\bigr|\,d\mu_{F,p}
\le \|\varphi_\nu-\varphi\|_{C(J)}
\]
and
\[
\left|
\int \varphi_\nu(\Phi_h)\,d\mu_{h,p}
-
\int \varphi(\Phi_h)\,d\mu_{h,p}
\right|
\le
\int \bigl|\varphi_\nu(\Phi_h)-\varphi(\Phi_h)\bigr|\,d\mu_{h,p}
\le \|\varphi_\nu-\varphi\|_{C(J)}.
\]

The two integrals with $\varphi_\nu$ are equal for every $\nu$.
Taking the limit, we get
\[
\int \varphi(\Phi_F)\,d\mu_{F,p}
=
\int \varphi(\Phi_h)\,d\mu_{h,p}.
\]
\end{proof}

\begin{theorem}[\cite{Simons1962,Olmos}]
\label{thm:berger-simons}
Let $(M,g)$ be a connected Riemannian manifold of dimension
at least two. Suppose that the restricted holonomy group
$\operatorname{Hol}_p^0(g)$ acts irreducibly on $T_pM$.
Then either $\operatorname{Hol}_p^0(g)$ acts transitively
on the unit sphere in $T_pM$, or $(M,g)$ is locally
symmetric of rank at least two.
\end{theorem}

\begin{theorem}
\label{thm:orthogonal-kobayashi-rigidity1}
Let $M$ be a connected complex manifold of dimension $n\geq 2$.
Let $F$ be a smooth strongly pseudoconvex K\"ahler--Berwald
metric on $M$, and let $h$ be a compatible K\"ahler metric.
Fix $p\in M$ and $\varepsilon\in\{1,-1\}$. Then the following
conditions are equivalent.

\begin{enumerate}
\item     $\varepsilon\Phi_F(v;\xi)>0$  for all nonzero vectors $v,\xi\in T_p^{1,0}M$
with $h_p(v,\xi)=0$.

\item  $\varepsilon\Phi_F(v;\xi)>0$  for all nonzero vectors $v,\xi\in T_p^{1,0}M$
with $g_v(v,\xi)=0$.
\item There is a constant $c>0$ such that
$F^2(z,w)=c\,h_z(w,w)$ for all $(z,w)\in T^{1,0}M$, and
$\varepsilon B_h(v,\xi)>0$  for all nonzero vectors $v,\xi\in T_p^{1,0}M$
with $g_v(v,\xi)=0$.
\end{enumerate}
\end{theorem}

\begin{proof}
We first show that either (1) or (2) implies (3).
Let  $V=T_p^{1,0}M$, $G=F^2$, and
$\mathscr R_\xi=R^\nabla(\xi,\bar\xi)$, where $\nabla$ is the
common connection. By \eqref{eq:kob}, we have
\[
\Phi_F(v;\xi)=\frac{g_v(\mathscr R_\xi v,v)}{G(v)}.
\]
Assume that (1) or (2) holds. Then $R^\nabla_p\ne0$.

Suppose that the restricted holonomy group $\operatorname{Hol}_p^0(h)$
does not act transitively on the $h_p$-unit sphere. We will prove
that there are nonzero vectors $v,\xi,\eta\in V$ and a real
number $\lambda\ne0$ such that
\begin{equation}\label{eq:orthogonal-kobayashi-null-pair}
\mathscr R_\xi v=0,\qquad
\mathscr R_\eta v=0,\qquad
\mathscr R_\eta\xi=\lambda\xi.
\end{equation}

If the restricted holonomy is reducible, by the local K\"ahler
de Rham decomposition (\cite{KN}) we have an orthogonal splitting
$V=V_1\oplus V_2$ into the tangent spaces of two local
K\"ahler product factors. Since $R^\nabla_p\ne0$, we may take
the first factor to have nonzero curvature at $p$. Its curvature
is of type $(1,1)$, so we can choose a vector
$\eta\in V_1$ such that $\mathscr R_\eta|_{V_1}\ne0$. This operator is
$h_p$-self-adjoint. Choose an eigenvector $\xi\in V_1$ with
eigenvalue $\lambda\ne0$, and choose any nonzero $v\in V_2$.
By the product curvature formula, both $\mathscr R_\eta v=0$
and $\mathscr R_\xi v=0$. Thus we have \eqref{eq:orthogonal-kobayashi-null-pair}.

If the restricted holonomy is irreducible,  then  $h$ is locally
Hermitian symmetric of rank at least two by the Berger--Simons
theorem (\cite{Simons1962,Olmos}). By the polydisk
theorem(\cite{Mok1989,Helgason1978}),
there is a totally geodesic complex submanifold through $p$
that is locally a product of at least two complex curves of
nonzero constant curvature. Take nonzero $v$ and $\xi$ tangent
to different curve factors. By total geodesy, we can compute the curvature on the product.
We get
\[
\mathscr R_\xi v=0,\qquad
\mathscr R_\xi\xi=\lambda\xi,\qquad \lambda\ne0.
\]
Hence we can take $\eta=\xi$ in
\eqref{eq:orthogonal-kobayashi-null-pair}.

Since $\mathscr R_\eta$ is $h_p$-self-adjoint and $v$
and $\xi$ belong to distinct eigenspaces, we have $h_p(v,\xi)=0$.
By Lemma~\ref{lem:curvature-flow}, the complex-linear map
$A_t=e^{it\mathscr R_\eta}$ preserves $G_p$. By taking the fiber Levi form of $G_p\circ A_t=G_p$, we obtain
\[
g_{A_t v}(A_tu,A_tw)=g_v(u,w).
\]
Since $A_t v=v$ and $A_t\xi=e^{it\lambda}\xi$, we obtain
\[
g_v(v,\xi)=g_v(A_t v,A_t\xi)
=e^{-it\lambda}g_v(v,\xi).
\]
For $t$ such that $e^{-it\lambda}\ne1$, we have $g_v(v,\xi)=0$.
Since $\mathscr R_\xi v=0$, we also have $\Phi_F(v;\xi)=0$.
This pair contradicts the strict sign condition in (1) or (2).
Thus $\operatorname{Hol}_p^0(h)$ acts transitively on the
$h_p$-unit sphere. Since parallel transport preserves $G$,
we see that $G_p$ is constant on this sphere. By homogeneity,
$G_p=c\,h_p$ for some $c>0$.

Let $P_\gamma$ be parallel transport along a path from $p$ to $x$.
Since it preserves both $G$ and $h$, we have
\[
G_x(P_\gamma v)=G_p(v)=c\,h_p(v,v)
=c\,h_x(P_\gamma v,P_\gamma v).
\]
Thus $F^2=c\,h$ on $M$.

Since $g_v=c\,h$, the two orthogonality conditions agree. Also,
\[
\Phi_F(v;\xi)
=\frac{h(\mathscr R_\xi v,v)}{h(v,v)}
=\frac{h(\xi,\xi)}{2}\,B_h(v,\xi).
\]
For $\xi\ne0$, the factor $h(\xi,\xi)/2$ is positive.
Thus (1) or (2) implies (3), and the same formula shows that
(3) implies both (1) and (2).

\end{proof}

The orthogonal Kobayashi curvature of $F$ is strictly positive
(respectively, nonnegative) at $p$ if
$\Phi_F(v;\xi)>0$ (respectively, $\Phi_F(v;\xi)\geq 0$)
for every pair of nonzero vectors $v,\xi\in T_p^{1,0}M$
satisfying $g_v(v,\xi)=0$.

\begin{theorem}
\label{cor:orthogonal-kobayashi-projective-space}
Let $(M,F)$ be a compact connected strongly pseudoconvex
K\"ahler--Finsler manifold of dimension $n\ge2$. Suppose that
the orthogonal Kobayashi curvature is nonnegative everywhere
and strictly positive at some point. Then $F$ is induced by
a K\"ahler metric, and $M$ is biholomorphic to $\mathbb{CP}^n$.
\end{theorem}

\begin{proof}
By Theorem~\ref{thm:main}, $F$ is K\"ahler--Berwald.
Choose a compatible K\"ahler metric $h$ and fix a point $p$
where the orthogonal Kobayashi curvature is strictly positive.
By Theorem~\ref{thm:orthogonal-kobayashi-rigidity1}, we have
$F^2=c\,h$ for some constant $c>0$. Hence $g_v=c\,h$ and
\[
\Phi_F(v;\xi)=\frac{h(\xi,\xi)}{2}B_h(v,\xi).
\]
Thus $h$ has nonnegative orthogonal holomorphic bisectional
curvature everywhere and positive orthogonal holomorphic
bisectional curvature at $p$.

Under the stated quasi-positive hypothesis, we use the fact
that the restricted holonomy of $h$ acts transitively on the
unit sphere, as shown in the proof of
Theorem~\ref{thm:orthogonal-kobayashi-rigidity1}. Thus $h$ has
irreducible restricted holonomy. By the result of  Gu and Zhang in
\cite{GuZhang2010},
either $M$ is biholomorphic to $\mathbb{CP}^n$ or $(M,h)$ is
an irreducible compact Hermitian symmetric space of rank at
least two. If    $(M,h)$ is
an irreducible compact Hermitian symmetric space of rank at
least two,  then  for two orthogonal  tangent vectors $v$ and $\xi$ in two distinct
factors of a totally geodesic product of complex curves
through $p$ we have $B_h(v,\xi)=0$.
It is impossible. Therefore $M$
is biholomorphic to $\mathbb{CP}^n$.
\end{proof}

In complex dimension $n\geq 2$, a strict sign of the Kobayashi
curvature on all nonzero pairs implies the same strict sign
on orthogonal pairs, so Theorem~\ref{thm:kobayashi-rigidity} follows from
Theorems~\ref{thm:orthogonal-kobayashi-rigidity1}
and~\ref{cor:orthogonal-kobayashi-projective-space}.
The case $n=1$ is immediate.

\section{Holomorphic sectional curvature of K\"ahler--Berwald metrics}
\label{sec:global-extensions}

In this section, we compare the holomorphic sectional curvatures
$K_F$ and $K_h$. Let $F$ be a smooth strongly pseudoconvex
K\"ahler--Berwald metric on $M$, and let $h$ be any compatible
K\"ahler metric. We use the normalization
\[
K_F(v)=\frac{2\Phi_F(v;v)}{G(v)},\qquad K_h(v)=B_h(v,v).
\]
We use the notation $R^i{}_{aj\bar k}$ and $P^i(v)$ from
\eqref{eq:basecurv}. We write
\[
P(v)=P^i(v)\frac{\partial}{\partial z^i},
\qquad
R^h_{a\bar b j\bar k}
=h_{i\bar b}R^i{}_{a j\bar k}, \qquad
Q_p(v)=h_p(P(v),v).
\]
By the curvature symmetries of the K\"ahler metric $h$,
we have
\[
Q_p(v)=h_p(P(v),v)
=R^h_{a\bar b j\bar k}
v^av^j\bar v^b\bar v^k\in\mathbb R.
\]
By the definition of $K_h$, we have
\begin{equation}\label{eq:Q}
K_h(v)=\frac{2Q_p(v)}{h_p(v,v)^2}.
\end{equation}

\begin{lemma}\label{lem:quartic-verified}
For fixed $p\in M$, we have
\[
\frac{\partial Q_p}{\partial\bar v^\ell}
=2h_{i\bar\ell}P^i(v).
\]
Moreover, if $e$ is a critical point of $Q_p$
restricted to the $h_p$-unit sphere, then
\[
P(e)=Q_p(e)e.
\]
\end{lemma}

\begin{proof}
By the K\"ahler curvature symmetry
$R^h_{a\bar b j\bar k}=R^h_{a\bar k j\bar b}$,
we have
\begin{align} \label{eq:qpe}
\frac{\partial Q_p}{\partial\bar v^\ell}
&=R^h_{a\bar\ell j\bar k}v^av^j\bar v^k
 +R^h_{a\bar b j\bar\ell}v^av^j\bar v^b=2h_{i\bar\ell}P^i(v).
\end{align}
Let $\rho(v)=h_p(v,v)$. At a critical point $e$ on $\{\rho=1\}$,
we have
\begin{equation}\label{eq:lagrange-multiplier}
(dQ_p)_e=\lambda(d\rho)_e,\qquad \lambda\in\mathbb R .
\end{equation}
Thus $2h_{i\bar\ell}P^i(e)=\lambda h_{i\bar\ell}e^i$.
By contraction with $\bar e^\ell$, $\lambda=2Q_p(e)$.
Since $h_p$ is positive definite, $P(e)=Q_p(e)e$.
\end{proof}

For each $p\in M$, set
\[
m_p=\min_{h_p(v,v)=1}G(p,v),
\qquad
M_p=\max_{h_p(v,v)=1}G(p,v).
\]
Since the $h_p$-unit sphere is compact, we have
\[
0<m_p\le M_p<\infty.
\]
By the homogeneity of $G$, we obtain
\[
m_p h_p(v,v)\le G(p,v)\le M_p h_p(v,v).
\]

\begin{theorem}\label{th:sign-transfer}

Let $F$ be a smooth strongly pseudoconvex K\"ahler--Berwald
metric, and let $h$ be a compatible K\"ahler metric.
We fix $p\in M$. On $T_p^{1,0}M\setminus\{0\}$, we have
\[
\begin{array}{rcl@{\qquad}rcl}
K_F(p,v)>0\quad\forall v\ne0
&\Longrightarrow&
K_h(p,v)>0\quad\forall v\ne0,
\\
K_F(p,v)\ge0\quad\forall v\ne0
&\Longrightarrow&
K_h(p,v)\ge0\quad\forall v\ne0,
\\
K_F(p,v)<0\quad\forall v\ne0
&\Longrightarrow&
K_h(p,v)<0\quad\forall v\ne0,
\\
K_F(p,v)\le0\quad\forall v\ne0
&\Longrightarrow&
K_h(p,v)\le0\quad\forall v\ne0.
\end{array}
\]
More generally, if $0\le a\le b$, then we have
\[
\begin{aligned}
a\le K_F\le b
&\ \Longrightarrow\quad a m_p\le K_h\le b M_p,\\
-b\le K_F\le-a
&\ \Longrightarrow\quad -b M_p\le K_h\le-a m_p.
\end{aligned}
\]
Here each inequality is required for all nonzero directions at $p$.
\end{theorem}

\begin{proof}
Let $e_-$ and $e_+$ be points of minimum and maximum of $Q_p$
on $\Sigma_p=\{v:h_p(v,v)=1\}$. By Lemma~\ref{lem:quartic-verified},
$P(e_\pm)=Q_p(e_\pm)e_\pm$. By \eqref{eq:HSC} and Euler's identity,
\[
K_F(p,e_\pm)=\frac{2Q_p(e_\pm)G_i(e_\pm)e_\pm^i}{G(p,e_\pm)^2}
            =\frac{2Q_p(e_\pm)}{G(p,e_\pm)} .
\]
By \eqref{eq:Q}, the directions $e_\pm$ are also points of
minimum and maximum of $K_h$ on $\Sigma_p$. So we have
\[
\min K_h=G(p,e_-)K_F(p,e_-),\qquad
\max K_h=G(p,e_+)K_F(p,e_+).
\]
Since
$m_p\le G(p,e_\pm)\le M_p$ and $a,b\ge0$ we get
\[
\begin{aligned}
K_F\ge a &\ \Longrightarrow\quad \min K_h\ge a m_p,&
K_F\le- a&\ \Longrightarrow\quad \max K_h\le -a m_p,\\
K_F\le b &\ \Longrightarrow\quad \max K_h\le b M_p,&
K_F\ge-b &\ \Longrightarrow\quad \min K_h\ge-b M_p.
\end{aligned}
\]
Hence, we  prove the theorem.
\end{proof}

We say that $F$ is convex at $p$  if the real fiber Hessian of $G=F^2$
is positive semidefinite at every nonzero vector in $T_p^{1,0}M$.

\begin{theorem}\label{th:strong-convex-signs}
Let $F$ be a smooth strongly pseudoconvex K\"ahler--Berwald
metric on $M$, and let $h$ be any compatible K\"ahler metric.
Fix $p\in M$ and assume that $F$ is convex at $p$.
Then positivity, nonnegativity, negativity and nonpositivity of $K_h$  at $p$ each imply the same property of $K_F$.
If $0\le a\le b$,  we have
\[
\begin{aligned}
a\le K_h\le b &\ \Longrightarrow\quad a/M_p\le K_F\le b/m_p,\\
-b\le K_h\le-a &\ \Longrightarrow\quad -b/m_p\le K_F\le-a/M_p.
\end{aligned}
\]
Here each inequality is required for all nonzero directions at $p$.
\end{theorem}

\begin{proof}
Let $e$ be a critical point of $K_F$ on
$\Sigma_p=\{v:h_p(v,v)=1\}$. By the multiplier rule and
zero-degree homogeneity, with $\sigma(v)=h_p(v,v)$, we have
\[
d_vK_F(e)=\lambda d_v\sigma(e),\qquad
0=d_vK_F(e)[e]=2\lambda .
\]
We put $c=K_F(p,e)/2$ and $X=P(e)-cG(p,e)e$. By
Lemma~\ref{lem:defect}, we also have
\[
2g_e(X,X)=\overline{A_e(X,X)} .
\]
By the semidefinite form of
Lemma~\ref{lem:real-convexity-criterion}, $|A_e(X,X)|\le g_e(X,X)$.
Hence $2g_e(X,X)\le g_e(X,X)$. Since $g_e$ is positive
definite, $X=0$ and $P(e)=cG(p,e)e$. By \eqref{eq:Q}
and $h_p(e,e)=1$, we get
\begin{equation}\label{eq:critical-sectional-comparison}
K_h(p,e)=2h_p(P(e),e)=G(p,e)K_F(p,e).
\end{equation}
We take $u_-,u_+\in\Sigma_p$ at the minimum and maximum of $K_F$.
Then
\[
\min K_F=\frac{K_h(p,u_-)}{G(p,u_-)},\qquad
\max K_F=\frac{K_h(p,u_+)}{G(p,u_+)} .
\]
Since
$m_p\le G(p,u_\pm)\le M_p$ and $a,b\ge0$ we get
\[
\begin{aligned}
K_h\ge a &\ \Longrightarrow\quad \min K_F\ge a/M_p,&
K_h\le- a&\ \Longrightarrow\quad \max K_F\le -a/M_p,\\
K_h\le b &\ \Longrightarrow\quad \max K_F\le b/m_p,&
K_h\ge-b &\ \Longrightarrow\quad \min K_F\ge-b/m_p.
\end{aligned}
\]
Hence, we prove the theorem.
\end{proof}

\begin{theorem}\label{th:flat}
Let $F$ be a strongly pseudoconvex K\"ahler--Finsler metric.
Then $K_F\equiv0$ if and only if $F$ is locally complex Minkowski.
In this case, the induced connection $\nabla$ is flat.
\end{theorem}

\begin{proof}
By Theorem~\ref{thm:main}, $F$ is K\"ahler--Berwald. We take
a compatible K\"ahler metric $h$. If $K_F=0$, by
Theorem~\ref{th:sign-transfer} we have $K_h=0$. Thus at every
$p$, the quartic $Q_p(v)=R^h_{a\bar b j\bar k}v^av^j\bar v^b\bar v^k$
vanishes. By symmetry in $a,j$ and in $\bar b,\bar k$,
\[
4R^h_{a\bar b j\bar k}(p)=
 \vp_a\vp_j\vp_{\bar b}\vp_{\bar k}Q_p=0.
\]
Thus $R^\nabla=R^h=0$. Locally we choose a parallel frame
$E_1,\ldots,E_n$. Since $\nabla^{0,1}=\bar\partial$, the frame
is holomorphic. Since $\nabla$ has zero torsion, we get
\[
[E_i,E_j]=\nabla_{E_i}E_j-\nabla_{E_j}E_i=0.
\]
By the holomorphic Frobenius theorem, there are coordinates in
which $E_i=\partial_i$. Then $a^i_{jk}=N^i_j=0$. By
\eqref{eq:conserve}, $\partial_jG=\partial_{\bar j}G=0$,
so $F$ is locally complex Minkowski.

Conversely, in coordinates with $F(z,v)=F(v)$, we have
$N^i_j=\Gamma^i_{jk}=R^i{}_{aj\bar k}=0$. By \eqref{eq:HSC}, $K_F=0$.
\end{proof}

We obtain an application  by  using  Theorem~\ref{th:sign-transfer} together with the
following results for compact K\"ahler manifolds.

\begin{theorem}[\cite{Yang2018}]
\label{th:known-positive}
A compact connected K\"ahler manifold with positive holomorphic
sectional curvature is projective and rationally connected.
\end{theorem}

\begin{theorem}[\cite{TosattiYang2017}]
\label{th:known-nonpositive}
If a compact K\"ahler manifold $X$ has nonpositive
holomorphic sectional curvature, then $K_X$ is nef.
If the curvature is negative, then $K_X$ is ample.
\end{theorem}

\begin{proof}[Proof of Theorems~\ref{thm:intro-positive-sectional}--\ref{thm:intro-negative-sectional}]
By Theorems~\ref{thm:main} and
\ref{thm:intro-compatible}, there exists a
compatible K\"ahler metric $h$ on $M$.
By Theorem~\ref{th:sign-transfer}, the corresponding
sign conditions hold for the holomorphic sectional
curvature $K_h$.

If $K_F>0$, then $K_h>0$. The result follows
from Theorem~\ref{th:known-positive}.
If $K_F\le0$, then $K_h\le0$. By
Theorem~\ref{th:known-nonpositive},
the canonical bundle $K_M$ is nef.
Finally, if $K_F<0$, then $K_h<0$.
The same theorem implies that $K_M$ is ample.
\end{proof}

\section{Constructions of K\"{a}hler-Berwald metrics}
\label{sec:holonomy-constructions}

\subsection{General constructions}

Let $(M,h)$ be a connected K\"ahler manifold. Fix $p\in M$
 and let $H=\Hol_p(h)$ be the full
holonomy group. Thus $H$ consists of the parallel transports
around all piecewise smooth loops based at $p$.

\begin{definition}\label{def:holonomy-minkowski-square}
We denote by $\mathscr M_H(T_p^{1,0}M)$ the continuous functions
$G_p: T_p^{1,0}M\to[0,\infty)$ that vanish at zero, are smooth and
positive away from zero, satisfy
\[
G_p(\lambda v)=|\lambda|^2G_p(v),\qquad
G_p(Av)=G_p(v)\quad(A\in H),
\]
and have positive definite vertical Levi form away from zero.
Thus $\sqrt{G_p}$ is an $H$-invariant strongly pseudoconvex
complex Minkowski metric.
\end{definition}

\begin{theorem}\label{thm:holonomy-minkowski-correspondence}
The restriction map
\[
F\longmapsto F^2(p,\cdot)
\]
is a bijection from the strongly pseudoconvex K\"ahler--Berwald
metrics compatible with $h$ onto $\mathscr M_H(T_p^{1,0}M)$.
For $G_p\in\mathscr M_H(T_p^{1,0}M)$, the corresponding metric  $F$ satisfies
\begin{equation}\label{eq:parallel-extension-minkowski}
F^2(x,v)=G_p(P_\gamma^{-1}v),
\end{equation}
where $P_\gamma$ is the parallel transport of $h$ along any
piecewise smooth path $\gamma$ from $p$ to $x$.

The metric $F$ is strongly convex if and only if $G_p$ has
positive definite real Hessian on $T_p^{1,0}M\setminus\{0\}$.
The length distances of $F$ and $h$ are uniformly equivalent.
In particular, $F$ is complete if and only if $h$ is complete.
\end{theorem}

\begin{proof}
If $h$ is compatible with $F$, then by Corollary~\ref{cor:parallel},
the parallel transport preserves $G=F^2$. Thus its restriction lies
in $\mathscr M_H(T_p^{1,0}M)$.  Since the parallel transport preserves $F^2$, we have
$F^2(x,v)=F^2(p,P_\gamma^{-1}v)$.
Thus $F$ is determined by $F^2(p,\cdot)$.

Conversely, take $G_p\in\mathscr M_H(T_p^{1,0}M)$. For paths
$\gamma,\eta:p\to x$, we have $P_\eta^{-1}P_\gamma\in H$. Thus
\[
G_p(P_\eta^{-1}v)
 =G_p(P_\eta^{-1}P_\gamma P_\gamma^{-1}v)
 =G_p(P_\gamma^{-1}v).
\]
We get a path-independent function $G(x,v)$. Locally we choose
a fixed path to the center $x_0$ of a coordinate ball and append
the line segment from $x_0$ to $x$. The inverse parallel
transports $A(x):T_x^{1,0}M\to T_p^{1,0}M$ depend smoothly on $x$.
By $G(x,v)=G_p(A(x)v)$,
\[
\begin{aligned}
g_{x,v}(u,w)&=g_{p,A(x)v}(A(x)u,A(x)w),\\
D^2_{\mathbb R}G(x,v)[u,w]&=
 D^2_{\mathbb R}G_p(A(x)v)[A(x)u,A(x)w].
\end{aligned}
\]
Thus $G$ is smooth on the slit bundle and the two Hessian
conditions are preserved. By compactness of the $h_p$-unit
sphere and parallel transport, for some $0<m_0\le M_0$ we have
\[
m_0 h_x(v,v)\le G(x,v)\le M_0 h_x(v,v),\qquad
\sqrt{m_0}\,d_h\le d_F\le\sqrt{M_0}\,d_h .
\]
By the first bound, $G$ is continuous at zero. By the second,
the two metrics are complete under the same conditions.

Let $C^i_{jk}$ be the Chern coefficients of $h$. Along a
parallel vector field,
\[
0=\frac{\dd G}{\dd t}
 =2\operatorname{Re}
  \bigl((\partial_jG-C^i_{jk}v^kG_i)\dot z^j\bigr).
\]
Since $\dot z$ is arbitrary, we have
$\partial_jG=C^i_{jk}v^kG_i$. By $\vp_{\bar\ell}$, we get
$G_{\bar\ell;j}=C^i_{jk}v^kg_{i\bar\ell}$. By \eqref{eq:nonlinear}
and \eqref{eq:GammaN},
\[
N^i_j=C^i_{jk}v^k,\qquad
\Gamma^i_{jk}=\vp_k N^i_j=C^i_{jk}=C^i_{kj}.
\]
Thus $F=\sqrt G$ is K\"ahler--Berwald and compatible with $h$.
By \eqref{eq:parallel-extension-minkowski}, the extension is
unique.
\end{proof}

\begin{corollary}\label{cor:projective-holonomy-minkowski}
Every $G_p\in\mathscr M_H(T_p^{1,0}M)$  has a unique expression
\[
G_p(v)=h_p(v,v)\varphi([v])\qquad (v\ne0),
\]
where $\varphi$ is a smooth positive $H$-invariant
function on $\mathbb P(T_p^{1,0}M)$.
\end{corollary}
\begin{proof}
Since $G_p(v)$ and $h_p(v,v)$ have the same complex homogeneity,
the formula
\[
\varphi([v])=\frac{G_p(v)}{h_p(v,v)}
\]
defines a smooth positive function on $\mathbb P(T_p^{1,0}M)$
and determines it uniquely.
Moreover, since both $G_p$
and $h_p$ are invariant under $H$,  for $A\in H$ we have
\[
\varphi([Av])
=\frac{G_p(Av)}{h_p(Av,Av)}
=\frac{G_p(v)}{h_p(v,v)}
=\varphi([v]).
\]
\end{proof}

We say that a function $u$ on $\mathbb P(T^{1,0}M)$
is parallel if
\[
u(y,[P_\gamma v])=u(x,[v])
\]
for every piecewise smooth path $\gamma$ from $x$ to $y$
and every nonzero $v\in T_x^{1,0}M$.

\begin{corollary}\label{cor:parallel-function-construction}
Let $u$ be a smooth positive parallel function on
$\mathbb P(T^{1,0}M)$. Set
\[
G(x,v)=h_x(v,v)u(x,[v])\quad(v\ne0),
\qquad G(x,0)=0.
\]
Fix $p\in M$,  if $G_p=G(p,\cdot)$ satisfies
\begin{equation}\label{eq:parallel-function-convexity}
\left(\frac{\partial^2 G_p}{\partial v^i\,\partial\bar v^j}\right)>0
\qquad\text{for every }v\in T_p^{1,0}M\setminus\{0\},
\end{equation}
then $F=\sqrt G$ is a strongly pseudoconvex K\"ahler--Berwald
metric compatible with $h$. If $h$ is complete, then $F$ is
complete. If the real Hessian of $G_p$ is positive definite, then $F$ is strongly convex.
\end{corollary}

\begin{proof}
It follows immediately from the definition that $G_p\in\mathscr M_H(T_p^{1,0}M)$.
Since $G$ is the parallel extension of $G_p$, the result
follows from Theorem~\ref{thm:holonomy-minkowski-correspondence}.
\end{proof}

Let $k\geq1$ be an integer and
write $s_x(v)=h_x(v,v)$ in the following two examples.

\begin{example}\label{thm:curvature-function-construction}
Let $(M,h)$ be a Hermitian manifold with $\nabla^hR^h=0$. For $v\ne0$,  We set
\[
q_x(v)=h_x(R^h(v,\bar v)v,v),~
\Psi(x,[v])=\frac{q_x(v)^k}{s_x(v)^{2k}},  v\in T^{1,0} M.
\]
Since the parallel transport preserves
$q$ and $s$, the quotient $\Psi$  is  a smooth parallel function
on $\mathbb P(T^{1,0}M)$.
\end{example}

\begin{example}\label{thm:one-form-function-construction}
Let $(M,h)$ be a Hermitian manifold  and  $\theta_1,\ldots,\theta_N$ be parallel holomorphic one-forms.
For $v\ne0$,  we set
\[
\Psi(x,[v])
=\frac{\sum_{a=1}^N|\theta_a(v)|^{2k}}{s_x(v)^k}.
\]
 Since the parallel transport preserves
each $\theta_a$ and $s$, the quotient $\Psi$  is  a smooth parallel function
on $\mathbb P(T^{1,0}M)$.
\end{example}

\subsection{Explicit examples of strongly pseudoconvex K\"{a}hler-Berwald metrics}

On a product of K\"ahler manifolds, we use the squared length of
each component of a tangent vector to construct strongly
pseudoconvex and   nonconvex complex Finsler metrics.

Let $M=\prod_{j=1}^r M_j$, where $r\ge2$ and each $(M_j,h_j)$
is a positive-dimensional K\"ahler manifold. Let $h$ be the product metric on $M$.
For $v=(v_1,\ldots,v_r)\ne0$, we put
\begin{equation} \label{denf111}
s_j=h_j(v_j,v_j),\qquad
s=\sum_{j=1}^r s_j,\qquad
t_j=\frac{s_j}{s},\qquad
X=\sum_{j=1}^r t_j^2,\qquad
Y=\sum_{j=1}^r t_j^3.
\end{equation}
Each $s_j$ is preserved by the parallel transport.
Thus $X$ is a smooth parallel function on $\mathbb P(T^{1,0}M)$.
Since $t_j\ge0$ and $\sum_{j=1}^r t_j=1$, we have $1/r\le X\le1$.

\begin{proposition}\label{prop:product-profiles}
Let $f$ be smooth and positive on a neighborhood of $[1/r,1]$.
Set $q(t)=-f'(t)/f(t)$ and assume $q\ge0$ on $[1/r,1]$.
Suppose that for every $t\in[1/r,1)$ at least one of the
following conditions holds:
\begin{enumerate}
\item[\textup{(A)}]
$q(t)+4t(1-t)\max\{q'(t),0\}<1$.
\item[\textup{(B)}]
$2(1-t)q(t)<1$ and $(1-t)q'(t)\le q(t)$.
\end{enumerate}
Then the function $F$ defined by
\begin{equation}\label{eq:product-example-metric}
F^2(z,v)=s f(X)\quad(v\ne0),\qquad F(z,0)=0,
\end{equation}
is a strongly pseudoconvex K\"ahler--Berwald metric compatible
with $h$. It is complete if $h$ is complete. If $q(1/2)>1/2$,
then $F^2$ is nonconvex in every fiber.
\end{proposition}

\begin{proof}
We first compute the Levi form of $X$. By homogeneity, we may assume that $s(v)=1$.  Take $w$ with $h(w,v)=0$ and put
$a_j=h_j(w_j,v_j)$, $b_j=h_j(w_j,w_j)$ and $B=\sum_j b_j$.
Then $\sum_j a_j=0$. For $\zeta\in\mathbb C$ we have
\[
s_j(v+\zeta w)=t_j+\zeta a_j+\bar\zeta\bar a_j+|\zeta|^2 b_j,
\qquad s(v+\zeta w)=1+B|\zeta|^2.
\]
So  we obtain
\[
s_j(v+\zeta w)^2=t_j^2+2t_j(\zeta a_j+\bar\zeta\bar a_j)
  +\zeta^2a_j^2+\bar\zeta^2\bar a_j^2
  +2|\zeta|^2(t_jb_j+|a_j|^2)+O(|\zeta|^3).
\]

Since $s(v+\zeta w)=1+B|\zeta|^2$, we have
\[
X(v+\zeta w)
=
\left(\sum_j s_j(v+\zeta w)^2\right)
\left(1-2B|\zeta|^2+O(|\zeta|^4)\right).
\]
The constant term in the first factor is $\sum_j t_j^2=X(v)$.
Since the second factor has no linear terms, the coefficient
of $|\zeta|^2$ comes from
\[
2\sum_j(t_jb_j+|a_j|^2)\,|\zeta|^2\cdot 1
\;+\;
X(v)\cdot(-2B|\zeta|^2).
\]
Thus the coefficient of $\zeta\bar\zeta$ in the Taylor expansion
of $X(v+\zeta w)$ at $\zeta=0$ is
\[
2\sum_j(t_jb_j+|a_j|^2)-2BX(v).
\]
From the coefficients of $\zeta$ and $\zeta\bar\zeta$, and using
$\sum_j a_j=0$ and $\sum_j b_j=B$, we obtain
\begin{equation}\label{eq:product-profile-derivatives}
\begin{aligned}
\partial_v X(w)&=2\sum_jt_j a_j=2\sum_j(t_j-X)a_j,\\
\mathcal L_X(w,\bar w)&=2\sum_j(t_j-X)b_j+2\sum_j|a_j|^2,
\end{aligned}
\end{equation}
where $\mathcal L_X$ is the vertical Levi form of $X$.
Using $|a_j|\le\sqrt{t_jb_j}$ and the Cauchy--Schwarz inequality,
we obtain
\begin{equation} \label{eq: one-bound}
|\partial_v X(w)|^2
\le 4\left(\sum_j t_j(t_j-X)^2\right)B
=4(Y-X^2)B
\le 4X(1-X)B.
\end{equation}
The last inequality follows from $Y\le X$, since $0\le t_j\le1$.

We first show that $\mathcal L_X(w,\bar w)\le B$.
Order the indices so that $t_1\ge t_2\ge\cdots\ge t_r$.
For $t_j>0$, write
$w_j=\gamma_jv_j/\sqrt{t_j}+w_j^\perp$ with
$h_j(w_j^\perp,v_j)=0$. For $t_j=0$, set
$\gamma_j=0$ and $w_j^\perp=w_j$. Then
\[
a_j=\sqrt{t_j}\gamma_j,\qquad
b_j=|\gamma_j|^2+\|w_j^\perp\|_{h_j}^2.
\]
Since $\sum_j a_j=0$, by Cauchy--Schwarz we have
\[
t_1|\gamma_1|^2
=\left|\sum_{j=2}^r\sqrt{t_j}\gamma_j\right|^2
\le (1-t_1)\sum_{j=2}^r|\gamma_j|^2.
\]
Thus $|\gamma_1|^2\le (1-t_1)\sum_j|\gamma_j|^2$, and
\[
\begin{aligned}
\sum_j t_j|\gamma_j|^2
&\le t_2\sum_j|\gamma_j|^2+(t_1-t_2)|\gamma_1|^2\\
&\le t_1(1-t_1+t_2)\sum_j|\gamma_j|^2.
\end{aligned}
\]
By \eqref{eq:product-profile-derivatives}, we obtain
\[
\begin{aligned}
\mathcal L_X(w,\bar w)
&=\sum_j(4t_j-2X)|\gamma_j|^2
  +2\sum_j(t_j-X)\|w_j^\perp\|_{h_j}^2\\
&\le
\bigl(4t_1(1-t_1+t_2)-2X\bigr)\sum_j|\gamma_j|^2
+\frac12\sum_j\|w_j^\perp\|_{h_j}^2
\end{aligned}
\]
where we used $2(t_j-X)\le 2t_j(1-t_j)\le 1/2$.
Since $X\ge t_1^2+t_2^2$, we have
\[
4t_1(1-t_1+t_2)-2X
\le 4t_1(1-t_1)-2(t_1-t_2)^2=1-(2t_1-1)^2-2(t_1-t_2)^2 \le 1.
\]
Therefore,  we have
\begin{equation} \label{eq: two-bound}
\mathcal L_X(w,\bar w)\le \sum_j b_j=B.
\end{equation}
For $X<1$, choose an $h_i$-orthonormal basis in each factor,
and write $v_i^\alpha$ for the coordinates of $v_i$. Since
$s_i=\sum_\alpha |v_i^\alpha|^2$, we have
\[
\begin{aligned}
s^2(1-X)
&=\left(\sum_{j=1}^r s_j\right)^2-\sum_{j=1}^r s_j^2\\
&=2\sum_{i<j}s_i s_j
=2\sum_{i<j}\sum_{\alpha,\beta}|v_i^\alpha v_j^\beta|^2.
\end{aligned}
\]
The products $v_i^\alpha v_j^\beta$ are holomorphic in the
fiber variables. Thus $\log(s^2(1-X))$ is plurisubharmonic
 in each fiber on $\{v: X<1\}$.

At $s(v)=1$ and $h(w,v)=0$, we have
$s(v+\zeta w)=1+B|\zeta|^2$, so
$\mathcal L_{\log s}(w,\bar w)=B$.
By the chain rule,
\[
\mathcal L_{\log(1-X)}(w,\bar w)
=-\frac{\mathcal L_X(w,\bar w)}{1-X}
 -\frac{|\partial_v X(w)|^2}{(1-X)^2}.
\]
Since $\log(s^2(1-X))=2\log s+\log(1-X)$, we obtain
\[
0\le\mathcal L_{\log(s^2(1-X))}(w,\bar w)
=2B-\frac{\mathcal L_X(w,\bar w)}{1-X}
    -\frac{|\partial_v X(w)|^2}{(1-X)^2}.
\]
Thus, we obtain
\begin{equation}\label{eq:product-profile-log-bound}
\mathcal L_X(w,\bar w)+\frac{|\partial_v X(w)|^2}{1-X}
\le 2(1-X)B.
\end{equation}

Since $G=sf(X)$ and $(\log f)'=-q$,  we obtain
\[
\mathcal L_{\log G}(w,\bar w)
=B-q(X)\mathcal L_X(w,\bar w)-q'(X)|\partial_v X(w)|^2.
\]
Suppose first that $X<1$. If \textup{(A)} holds, we use
 \eqref{eq: one-bound}  and \eqref{eq: two-bound} to obtain
\[
\mathcal L_{\log G}(w,\bar w)
\ge \bigl(1-q(X)-4X(1-X)\max\{q'(X),0\}\bigr)B>0
\]
for $w\ne0$.
If \textup{(B)} holds, then $q'(X)\le q(X)/(1-X)$.
By \eqref{eq:product-profile-log-bound}, we have
\[
\begin{aligned}
\mathcal L_{\log G}(w,\bar w)
&\ge B-q(X)\left(
\mathcal L_X(w,\bar w)
+\frac{|\partial_v X(w)|^2}{1-X}\right)\\
&\ge \bigl(1-2(1-X)q(X)\bigr)B>0
\end{aligned}
\]
for $w\ne0$.

Since $X\le1$, at a point where $X=1$ we have
$\partial_v X=0$ and $\mathcal L_X(w,\bar w)\le0$.
Since $q(1)\ge0$, we again have
$\mathcal L_{\log G}(w,\bar w)\ge B>0$ for $w\ne0$.
Thus $\mathcal L_{\log G}$ is positive definite on the
$h$-orthogonal complement of $v$.

By Euler's identity,  we have  $$(\partial_v\log G)(v)=1.$$
Differentiating with respect to $\bar v$, we obtain
$$\mathcal L_{\log G}(v,\bar u)=0$$ for every $u$.
Let  $u=u_\perp+cv$, where $h(u_\perp,v)=0$. Then
\[
\mathcal L_G(u,\bar u)
=G\left(
\mathcal L_{\log G}(u_\perp,\overline{u_\perp})
+\bigl|(\partial_v\log G)(u)\bigr|^2
\right).
\]
If $u_\perp\ne0$, then
$\mathcal L_{\log G}(u_\perp,\overline{u_\perp})>0$.
If $u_\perp=0$ and $u\ne0$, then $c\ne0$ and the second
term is positive. Thus $\mathcal L_G$ is positive definite.

Since $f(X)$ is a smooth positive parallel function,  by
Corollary~\ref{cor:parallel-function-construction} $F$ is
a K\"ahler--Berwald metric compatible with $h$. The metric
is complete if $h$ is complete.

In any fiber, choose unit vectors $e_1,e_2$ in two distinct
factors. Set $v=e_1+e_2$ and $w=e_1-e_2$. For $\tau\in\mathbb R$,
we have
\[
v+\tau w=(1+\tau)e_1+(1-\tau)e_2.
\]
Thus $s(v+\tau w)=2(1+\tau^2)$ and
\[
X(v+\tau w)
=\frac{(1+\tau)^4+(1-\tau)^4}{4(1+\tau^2)^2}
=\frac12+\frac{2\tau^2}{(1+\tau^2)^2}
=\frac12+2\tau^2+O(\tau^4).
\]
Since $G=sf(X)$ and $f'=-qf$, we obtain
\[
G(v+\tau w)
=2f(1/2)+2f(1/2)\bigl(1-2q(1/2)\bigr)\tau^2
+O(\tau^4).
\]
If $q(1/2)>1/2$, the coefficient of $\tau^2$ is negative.
Thus $G(v+\tau w)<G(v)$ for all sufficiently small nonzero
$\tau$.   It follows that
\[
G(v)>\frac{G(v+\tau w)+G(v-\tau w)}{2}.
\]
So $F^2$ is nonconvex
in every fiber.
\end{proof}

Choosing the following functions satisfying $q(1/2)>1/2$ and the indicated
condition of Proposition~\ref{prop:product-profiles}, we obtain explicit
strongly pseudoconvex and nonconvex
K\"ahler--Berwald metrics.
\[
\begin{array}{c|l|c}
f(t)&\text{Parameter range}&\text{Condition}\\ \hline
e^{-bt}&1/2<b<1&\mathrm{(A)}\\
(1+ct)^{-\beta}&c,\beta>0,\quad (1+c/2)/2<\beta c<1&\mathrm{(A)}\\
e^{-bt-dt^2}&b>1/2,\quad d>0,\quad b+4d<1&\mathrm{(A)}\\
(1-at)^\alpha&0<a<1,\quad 1-a/2<2\alpha a<1&\mathrm{(B)}
\end{array}
\]

\begin{proposition}\label{prop:product-profile-curvature}
Assume the hypotheses of Proposition~\ref{prop:product-profiles}.
Suppose each $h_j$ has constant holomorphic sectional curvature
$c_j$. Then for every $v\ne0$,
\begin{equation}\label{eq:product-example-curvature}
K_F(v)=\frac{\sum_j c_j t_j^2[1-2q(X)(t_j-X)]}{f(X)}.
\end{equation}
Each factor $1-2q(X)(t_j-X)$ is positive.  If $c_j=c\ne0$
for every $j$, then
\[
\frac{1}{r f(1/r)}\le \frac{K_F(v)}{c}\le\frac{1}{f(1)}.
\]
The lower bound is attained   when $t_1=\cdots=t_r=1/r$,
and the upper bound is attained  when $t_j=1$ for some $j$.
\end{proposition}

\begin{proof}
By the product curvature formula, the $j$-th component of
$P=R^h(v,\bar v)v$ is $$P_j=R^{h_j}(v_j,\bar v_j)v_j.$$
Since $K_{h_j}=c_j$,  it follows  from Lemma~\ref{lem:quartic-verified} that
\[
P_j=\frac{c_j}{2}s_jv_j.
\]
Since $s=\sum_i s_i$ and $X=s^{-2}\sum_i s_i^2$, we also have
\[
\frac{\partial X}{\partial s_j}
=\frac{2s_j}{s^2}-\frac{2\sum_i s_i^2}{s^3}
=\frac{2}{s}(t_j-X).
\]
Using $G=sf(X)$ and $f'=-qf$, we obtain
\[
\frac{\partial G}{\partial s_j}
=f(X)+2f'(X)(t_j-X)
=f(X)[1-2q(X)(t_j-X)].
\]
From the formulas for $K_F$ and $P_j$, we get
\[
\begin{aligned}
K_F(v)
=\frac{2(\partial_v G)(P)}{G^2}&=\frac{2}{s^2 f(X)^2}
  \sum_j \frac{\partial G}{\partial s_j}\frac{c_j}{2}s_j^2\\
&=\frac{\sum_j c_j t_j^2[1-2q(X)(t_j-X)]}{f(X)}.
\end{aligned}
\]

For $X=1$, we have $t_j-X\le 0$. Since $q(1)\ge 0$,  we have
$$1-2q(X)(t_j-X) \ge1.$$
Let $X<1$. If \textup{(A)} holds at $X$, then $0\le q(X)<1$.
Using $X\ge t_j^2$, we have
$$t_j-X\le t_j(1-t_j)\le1/4.$$
Thus
\[
1-2q(X)(t_j-X)\ge 1-\frac{q(X)}{2}>0.
\]
If \textup{(B)} holds at $X$ and  $t_j-X\le1-X$,  we get
\[
1-2q(X)(t_j-X)\ge 1-2(1-X)q(X)>0.
\]
So each factor $1-2q(X)(t_j-X)$ is positive.

If $c_j=c\ne0$ for every $j$, then
\[
\frac{K_F(v)}{c}=\frac{X-2q(X)(Y-X^2)}{f(X)}.
\]
By expanding the sums and using $\sum_j t_j=1$, we have
\[
\begin{aligned}
r(Y-X^2)&=\sum_{i<j}(t_i-t_j)^2(t_i+t_j-X),\\
rX-1&=\sum_{i<j}(t_i-t_j)^2.
\end{aligned}
\]
Since $t_i+t_j\le1$, we have $t_i+t_j-X\le1-X$.  Using $X\ge t_i^2+t_j^2$, we also have
\[
t_i+t_j-X  \le t_i(1-t_i)+t_j(1-t_j)\le\frac12.
\]
Since $(t_i-t_j)^2\ge0$, it follows that
\[
\begin{aligned}
r(Y-X^2)
&=\sum_{i<j}(t_i-t_j)^2(t_i+t_j-X)\\
&\le\min\{1/2,1-X\}\sum_{i<j}(t_i-t_j)^2\\
&=\min\{1/2,1-X\}(rX-1).
\end{aligned}
\]
Dividing by $r$ and using $Y-X^2=\sum_j t_j(t_j-X)^2\ge0$,
we obtain
\begin{equation}\label{eq:simplex-variance-bound}
0\le Y-X^2\le\min\{1/2,1-X\}(X-1/r).
\end{equation}
For $1/r<X<1$, condition \textup{(A)} implies $q(X)<1$,
and condition \textup{(B)} implies $2(1-X)q(X)<1$. In either
case, \eqref{eq:simplex-variance-bound} yields
\[
2q(X)(Y-X^2)<X-\frac1r.
\]
At $X=1/r$ and $X=1$, we have $Y-X^2=0$. Thus
\[
\frac1r\le X-2q(X)(Y-X^2)\le X,
\]
and the lower equality holds exactly when $X=1/r$.

Since $f$ is positive and nonincreasing, we obtain
\[
\frac{1}{r f(1/r)}
\le \frac{1}{r f(X)}
\le \frac{K_F(v)}{c}
\le \frac{X}{f(X)}
\le \frac{X}{f(1)}
\le \frac{1}{f(1)}.
\]
The lower bound is attained exactly when $X=1/r$, that is,
when $t_j=1/r$ for every $j$. The upper bound is attained
exactly when $X=1$, that is, when $t_j=1$ for some $j$.
\end{proof}

\begin{example}\label{ex:positive-projective-product}
Let $M=\prod_{j=1}^{\ell}\mathbb{CP}^{m_j}$, where $\ell\ge2$
and $m_j\ge1$. Equip each factor with the Fubini--Study metric
of holomorphic sectional curvature $4$. Set $b_j=h_j(v_j,v_j)$ and
\[
s=\sum_j b_j,\quad X=\frac{\sum_j b_j^2}{s^2}.
\]
The metric  $F$  defined by
\[
F^2(z,v)=s e^{-3X/4}\quad(v\ne0),\qquad F(z,0)=0,
\]
is  a complete  strongly pseudoconvex and nonconvex complex Finsler metric.
Its holomorphic sectional curvature satisfies the sharp bounds
\[
\frac{4e^{3/(4\ell)}}{\ell}\le K_F\le 4e^{3/4}.
\]
\end{example}

\begin{proof}
For $f(t)=e^{-3t/4}$, we have $q(t)=3/4$ and $q'(t)=0$.
So condition \textup{(A)} is satisfied and $q(1/2)>1/2$.
By Proposition~\ref{prop:product-profiles}, $F$ is a
strongly pseudoconvex and nonconvex K\"ahler--Berwald metric.
Since the product metric $s$ is complete, $F$ is complete.

Each factor $(\mathbb{CP}^{m_j}, h_j)$    has holomorphic sectional curvature $4$.
By Proposition~\ref{prop:product-profile-curvature}, we obtain
\[
\frac{4e^{3/(4\ell)}}{\ell}\le K_F\le 4e^{3/4}.
\]
\end{proof}

\begin{example}
\label{ex:nonpositive-hyperbolic-product}
Let $M=T^n\times \mathbb D^\ell$, where $n\ge0$
, $\ell\ge2$ and $\mathbb D$  is an unite disc.  Let  $h_0$  be  a flat metric on $T^n$ and $h_{\mathbb D}$ the Poincar\'e
metric of holomorphic sectional curvature $-1$ on each unit
disc $\mathbb D$.   If $s$ and $X$ are given by \eqref{denf111}, then the metric  defined by
\[
F^2(z,v)=s(1+X)^{-7/8}\quad(v\ne0),\qquad F(z,0)=0,
\]
is a complete strongly pseudoconvex and nonconvex complex Finsler metric. Its Kobayashi
curvature is nonpositive, and its holomorphic sectional curvature
has the sharp bounds
\[
 K_F\le
\begin{cases}
-\dfrac{(1+1/\ell)^{7/8}}{\ell}, & n=0,\\[4pt]
0, & n>0.
\end{cases}
\]
\end{example}

\begin{proof}
For $f(t)=(1+t)^{-7/8}$, we have
$$q(t)=7/[8(1+t)]<1,~~q'(t)<0,~ \mbox{ and } ~q(1/2)=7/12>1/2.$$
By  Proposition~\ref{prop:product-profiles} and the
completeness of the product metric $s$,  $F$ is   a complete strongly pseudoconvex and nonconvex complex Finsler metric.  By
Corollary~\ref{cor:griff}, we have $\Phi_F\le0$.

For $n=0$, the bounds follow from
Proposition~\ref{prop:product-profile-curvature}.
For $n>0$,  we get $K_F\le 0$  from
Proposition~\ref{prop:product-profile-curvature}.
This bound is attained in directions tangent to $T^n$.
\end{proof}

\section{K\"ahler--Berwald metrics with nonnegative Kobayashi curvature}
\label{sec:holonomy-classification}

\subsection{Invariant polynomials}
\label{subsec:mok-invariant-polynomials}
Let $(M,F)$ be a compact connected strongly pseudoconvex
K\"ahler--Finsler manifold with $\Phi_F\ge0$. By
Theorems~\ref{thm:main},~Theorem \ref{thm:compatible-metric}~ and Corollary~\ref{cor:griff},
we can choose a compatible K\"ahler metric $h$ with  $B_h\ge0$.
Let $(\widetilde M,\widetilde h)$ be the universal cover
with the lifted metric $\widetilde h$. By Mok's theorem \cite{Mok1988},
there is a holomorphic isometry
\begin{equation}\label{eq:mok-fixed-product}
I\colon(\widetilde M,\widetilde h)\longrightarrow
(\mathbb C^k,h_0)\times
\prod_{\alpha=1}^{m}(\mathbb{CP}^{n_\alpha},h_\alpha)
\times
\prod_{\beta=1}^{\ell}(S_\beta,h'_\beta).
\end{equation}
Here $h_0$ is a flat metric, each $h_\alpha$ has nonnegative holomorphic
bisectional curvature, and each $(S_\beta,h'_\beta)$ is an
irreducible compact Hermitian symmetric space of rank
$d_\beta\ge2$ with an invariant K\"ahler metric.
For the calculations below, we use $I$ to identify
$(\widetilde M,\widetilde h)$ with this product. We fix a
parallel unitary frame on the flat factor.

Fix
\[
p=(p_0,p_1,\ldots,p_m,p'_1,\ldots,p'_\ell)\in\widetilde M
\]
and write
\[
V=T_p^{1,0}\widetilde M
=V_0\oplus\bigoplus_{\alpha=1}^{m}V_\alpha
     \oplus\bigoplus_{\beta=1}^{\ell}W_\beta,
\]
where
\[
V_0=T_{p_0}^{1,0}\mathbb C^k,\qquad
V_\alpha=T_{p_\alpha}^{1,0}\mathbb{CP}^{n_\alpha},\qquad
W_\beta=T_{p'_\beta}^{1,0}S_\beta.
\]

Let $H=\operatorname{Hol}_p(\widetilde h)$ be the full holonomy
group, and set
\[
H_\alpha=\operatorname{Hol}_{p_\alpha}(h_\alpha),
\qquad
H'_\beta=\operatorname{Hol}_{p'_\beta}(h'_\beta).
\]
By the product connection and the trivial holonomy of the flat
factor, we have
\[
H=\prod_{\alpha=1}^{m}H_\alpha
  \times\prod_{\beta=1}^{\ell}H'_\beta.
\]
The group $H$ acts trivially on $V_0$. The groups $H_\alpha$
and $H'_\beta$ act by complex-linear isometries on $V_\alpha$
and $W_\beta$, respectively.

Since  $F^2(e^{\mathrm{i}\theta}v)=F^2(v)$,
the restriction of this scalar action to $V_0=\mathbb C^k$ is
\[
v_0\longmapsto e^{\mathrm{i}\theta}v_0.
\]
In the fixed unitary frame, we write $v_0=(z^1,\ldots,z^k)^T$
and $z^a=x^a+\mathrm{i}y^a$. We denote by $\mathbb R[(V_0)_{\mathbb R}]$ the algebra of real
polynomials in $x^1,y^1,\ldots,x^k,y^k$.  Its subalgebra
$\mathbb R[(V_0)_{\mathbb R}]^{U(1)}$ consists of the
polynomials $P$ satisfying
\[
P(e^{i\theta}v_0)=P(v_0)
\]
for every $v_0\in V_0$ and $\theta\in\mathbb R$.

\begin{lemma}\label{lem:mok-flat-invariants}
Let  $C_0=v_0v_0^*$. Then
$\mathbb R[(V_0)_{\mathbb R}]^{U(1)}$ is generated by
\[
(C_0)_{a\bar a}\quad (1\le a\le k),
\qquad
\operatorname{Re}\bigl((C_0)_{a\bar b}\bigr),\quad
\operatorname{Im}\bigl((C_0)_{a\bar b}\bigr)
\quad (1\le a<b\le k).
\]
\end{lemma}

\begin{proof}
The listed functions are invariant because
\[
(e^{\mathrm{i}\theta}v_0)(e^{\mathrm{i}\theta}v_0)^*
=v_0v_0^*.
\]

Let $P$ be a real invariant polynomial. The change of variables
from $x^a,y^a$ to $z^a,\bar z^a$ is invertible over $\mathbb C$,
so $P$ has a unique expansion in monomials in $z^a$ and $\bar z^a$.
Under the $U(1)$-action, we have
\[
z^{a_1}\cdots z^{a_r}\bar z^{b_1}\cdots\bar z^{b_s}
\longmapsto
e^{\mathrm{i}(r-s)\theta}
z^{a_1}\cdots z^{a_r}\bar z^{b_1}\cdots\bar z^{b_s}.
\]
If this monomial has coefficient $c\ne0$ in $P$, invariance
implies $e^{\mathrm{i}(r-s)\theta}c=c$ for every $\theta$.
Hence $r=s$, and we can write the monomial as
\[
\prod_{\nu=1}^{r}z^{a_\nu}\bar z^{b_\nu}
=\prod_{\nu=1}^{r}(C_0)_{a_\nu\bar b_\nu}.
\]
Thus $P$ is a polynomial in the entries of $C_0$.
Since $C_0$ is Hermitian, we can write $P$ as a polynomial in
the listed real functions with complex coefficients. Since $P$
is real-valued, we may replace each coefficient by its real part.
\end{proof}

\begin{lemma}\label{lem:projective-holonomy}
Let $h_\alpha$ be a K\"ahler metric on $\mathbb{CP}^{n_\alpha}$. Fix $p_\alpha\in\mathbb{CP}^{n_\alpha}$
and set $V_\alpha=T^{1,0}_{p_\alpha}\mathbb{CP}^{n_\alpha}$
and $H_\alpha=\Hol_{p_\alpha}(h_\alpha)$.
Then $H_\alpha$ acts transitively on the $h_\alpha$-unit
sphere in $V_\alpha$. In particular, we have
\[
\mathbb R[(V_\alpha)_{\mathbb R}]^{H_\alpha}
=\mathbb R[a_\alpha],
\]
where $a_\alpha(v_\alpha)=h_\alpha(v_\alpha,v_\alpha).$
\end{lemma}

\begin{proof}
Since $(\mathbb{CP}^{n_\alpha},h_\alpha)$ is  a compact and simply connected K\"{a}hler manifold,   its full and restricted holonomy
groups coincide.

If the real holonomy representation is reducible, then it follows from
the de Rham decomposition that a nontrivial product decomposition
of $(\mathbb{CP}^{n_\alpha},h_\alpha)$.
 By compactness,    there is no Euclidean
factor, and the parallel complex structure preserves each
nonflat factor.  Hence the manifold admits a K\"ahler product decomposition
$X\times Y$, where both factors have positive complex dimension.
Each factor has a nonzero K\"ahler class. By the K\"unneth formula,
\[
1=b_2(\mathbb{CP}^{n_\alpha})
=b_2(X\times Y)\ge b_2(X)+b_2(Y)\ge2.
\]
This is a contradiction. Therefore the real holonomy representation is irreducible.

By the Berger--Simons holonomy theorem, $H_\alpha$ acts
transitively on the unit sphere unless $h_\alpha$ is locally
symmetric of rank at least two. In the locally symmetric case,
the space is globally symmetric because it is complete and simply connected.
By the classification of irreducible compact
Hermitian symmetric spaces (\cite{Loos1977,Helgason1978}),
the one biholomorphic to $\mathbb{CP}^{n_\alpha}$ has rank one.
Hence $H_\alpha$  also  acts transitively in this case.

Let $P$ be an $H_\alpha$-invariant real polynomial and fix a unit
vector $e$.  Since $H_\alpha$ acts transitively on the
unit sphere, there exists an element of
$H_\alpha$ sending $e$ to $-e$.  By the invariance of $P$, we have
 $$P(te)=P(-te) \mbox{ for } t\in\mathbb R.$$
Thus $P(te)=q(t^2)$ for some real polynomial $q$. Each nonzero
$v_\alpha$ lies in the orbit of $\sqrt{a_\alpha(v_\alpha)}\,e$,
so
\[
P(v_\alpha)=P\bigl(\sqrt{a_\alpha(v_\alpha)}\,e\bigr)
=q\bigl(a_\alpha(v_\alpha)\bigr).
\]
The equality also holds at $v_\alpha=0$. Conversely, every
polynomial in $a_\alpha$ is invariant because $H_\alpha$
preserves $h_\alpha$.
\end{proof}

\begin{remark}\label{rem:projective-metric}
Every smooth strongly pseudoconvex K\"ahler--Berwald metric $F$
on $\mathbb{CP}^n$ is Hermitian. In fact, let $h$ be any
compatible K\"ahler metric. The parallel transport preserves $F$.
By Lemma~\ref{lem:projective-holonomy}, $F$ is constant on the
$h$-unit sphere in each tangent space. By the homogeneity and
parallel transport, we have
\[
F^2(x,v)=c\,h_x(v,v)
\]
for a  constant $c>0$.
By Theorem~\ref{thm:main}, the same conclusion holds for every
smooth strongly pseudoconvex K\"ahler--Finsler metric on
$\mathbb{CP}^n$.
\end{remark}

Let $(S_\beta,h'_\beta)$ be an irreducible Hermitian symmetric
space of compact or noncompact type with  rank $d_\beta\ge2$.
Fix $p'_\beta\in S_\beta$,  we  set
\[
W_\beta=T_{p'_\beta}^{1,0}S_\beta,\qquad
H'_\beta=\Hol^0_{p'_\beta}(h'_\beta).
\]
$H'_\beta$ is also the full holonomy group on  $S_\beta$ . Its action on
$W_\beta$ is the connected isotropy action of the simply
connected symmetric model (\cite{KN,Helgason1978}).

Set $\varepsilon_\beta=1$ in compact type and
$\varepsilon_\beta=-1$ in noncompact type.
Let
\[
R^{h'_\beta}_w=R^{h'_\beta}(w,\bar w),
\]
and  choose a Jordan
frame $e_1,\ldots,e_{d_\beta}$ normalized by
\[
R^{h'_\beta}_{e_i}e_i=2\varepsilon_\beta e_i,
\qquad
h'_\beta(e_i,e_j)=c_\beta\delta_{ij},
\qquad c_\beta>0.
\]
By the Jordan spectral theorem (\cite{Loos1977,Helgason1978}),
for every $v_\beta\in W_\beta$ there exists $B_\beta\in H'_\beta$
such that
\[
u_\beta=B_\beta v_\beta
=\sum_{i=1}^{d_\beta}t_i e_i,\qquad t_i\ge0.
\]
Applying the symmetric-space curvature formula
(\cite{KN}) to the totally geodesic
product determined by the Jordan frame, we obtain
\[
R^{h'_\beta}_{u_\beta}e_i
=t_i^2 R^{h'_\beta}_{e_i}e_i
=2\varepsilon_\beta t_i^2e_i.
\]

For $1\le j\le d_\beta$,  we define
\[
A_{\beta,j}(v_\beta)
=(2\varepsilon_\beta)^{1-j}
h'_\beta\!\left(
(R^{h'_\beta}_{v_\beta})^{j-1}v_\beta,v_\beta
\right).
\]
In particular, $A_{\beta,1}(v_\beta)=h'_\beta(v_\beta,v_\beta)$.
Since $H'_\beta$ preserves the metric and curvature, $A_{\beta,j}$ may be computed at $u_\beta=B_\beta v_\beta$. By the
curvature formula above, we have
\begin{equation}\label{eq: curvatureA}
A_{\beta,j}(v_\beta)=c_\beta\sum_{i=1}^{d_\beta}t_i^{2j}.
\end{equation}
Set
\[
\kappa_\beta
=\max_{h'_\beta(w,w)=1}
\varepsilon_\beta h'_\beta(R^{h'_\beta}_w w,w).
\]
For a unit vector $w$ with spectral coordinates $t_i$, we have
$$c_\beta\sum_i t_i^2=1. $$
So
\[
\varepsilon_\beta h'_\beta(R^{h'_\beta}_w w,w)
=2c_\beta\sum_i t_i^4
\le 2c_\beta\left(\sum_i t_i^2\right)^2
=\frac{2}{c_\beta}.
\]
Equality holds precisely when only one $t_i$ is nonzero.  Hence
$\kappa_\beta=2/c_\beta$.

\begin{lemma}\label{lem:mok-symmetric-invariants}
Let $(S_\beta,h'_\beta)$ be an irreducible Hermitian symmetric
space  with  rank $d_\beta\ge2$.  Then we have
\[
\mathbb R[(W_\beta)_{\mathbb R}]^{H'_\beta}
=
\mathbb R[A_{\beta,1},\ldots,A_{\beta,d_\beta}].
\]
\end{lemma}
\begin{proof}
Let $P$ be an $H'_\beta$-invariant real polynomial on $W_\beta$.
Restrict $P$ to the real span of the Jordan frame by setting
\[
p(t_1,\ldots,t_{d_\beta})
=P\left(\sum_{i=1}^{d_\beta}t_i e_i\right).
\]
The Weyl group acts on this span by signed permutations. Thus
$p$ is even in each $t_i$ and symmetric in the $t_i$. It follows
that $p$ is a symmetric polynomial in $t_1^2,\ldots,t_{d_\beta}^2$.
By Newton's identities, we can write
\[
p(t_1,\ldots,t_{d_\beta})=q(s_1,\ldots,s_{d_\beta}),
\qquad
s_j=\sum_{i=1}^{d_\beta}t_i^{2j},
\]
for a real polynomial $q$.

For $u_\beta=\sum_i t_i e_i$,  by \eqref{eq: curvatureA} we have
$A_{\beta,j}(u_\beta)=c_\beta s_j$. Hence
\[
P(u_\beta)
=q\left(
\frac{A_{\beta,1}(u_\beta)}{c_\beta},\ldots,
\frac{A_{\beta,d_\beta}(u_\beta)}{c_\beta}
\right).
\]
Let $v_\beta\in W_\beta$. By the Jordan spectral theorem,
we can choose $B_\beta\in H'_\beta$ such that
$u_\beta=B_\beta v_\beta$ lies in the real span of the frame.
By invariance, we get
\[
P(v_\beta)=P(u_\beta),\qquad
A_{\beta,j}(v_\beta)=A_{\beta,j}(u_\beta)
\quad (1\le j\le d_\beta).
\]
Substituting these equalities into the formula for $P(u_\beta)$,
we get
\[
P(v_\beta)
=q\left(
\frac{A_{\beta,1}(v_\beta)}{c_\beta},\ldots,
\frac{A_{\beta,d_\beta}(v_\beta)}{c_\beta}
\right).
\]
Conversely, every real polynomial in the $A_{\beta,j}$ is
$H'_\beta$-invariant because each $A_{\beta,j}$ is invariant.
\end{proof}

Write $v=(v_0,w)$, where $v_0\in V_0$ and
\[
w=(v_1,\ldots,v_m,w_1,\ldots,w_\ell),\qquad
v_\alpha\in V_\alpha,\quad w_\beta\in W_\beta.
\]
By Lemmas~\ref{lem:mok-flat-invariants}--%
\ref{lem:mok-symmetric-invariants}, we use the invariants
\[
C_0(v_0)=v_0v_0^*,\qquad
a_\alpha(v_\alpha)=h_\alpha(v_\alpha,v_\alpha),\qquad
A_{\beta,j}(w_\beta)\quad (1\le j\le d_\beta).
\]
The symmetric factors in the Mok theorem are of compact type,
so $\varepsilon_\beta=1$.

For $\zeta\in U(1)$, the diagonal circle acts by
$(v_0,w)\mapsto(\zeta v_0,\zeta w)$, and $U(1)_{V_0}$ acts
by $(v_0,w)\mapsto(\zeta v_0,w)$. We write $\widehat H$ for
the closure of the group generated by $H$ and the diagonal
circle in the unitary group of $(V,\widetilde h_p)$.
It is compact. By continuity, a function on $V$ is
$\widehat H$-invariant if and only if it is invariant under
both $H$ and the diagonal circle.

\begin{lemma}\label{lem:mok-phase-transfer}
With the notation above, we have
\[
\mathbb R[V_{\mathbb R}]^{\widehat H}
=
\mathbb R[V_{\mathbb R}]^{U(1)_{V_0}\times H}.
\]
This algebra is generated by
\[
(C_0)_{a\bar a},~~
\operatorname{Re}\bigl((C_0)_{a\bar b}\bigr)~(a<b),~~
\operatorname{Im}\bigl((C_0)_{a\bar b}\bigr)~(a<b),
~~ a_\alpha,~~ A_{\beta,j}.
\]
\end{lemma}

\begin{proof}
Write $v=(v_0,w)$ and fix $\zeta\in U(1)$. On each projective
factor, holonomy is transitive on spheres. On each symmetric
factor, the $A_{\beta,j}$ are unchanged by scalar multiplication
by $\zeta$ and determine the holonomy orbits by Newton's identities
and the Weyl group action. Therefore, there is $B\in H$ such that
$Bw=\zeta^{-1}w$.

For any $H$-invariant polynomial $P$, we have
\[
P(\zeta v_0,\zeta w)
=P(\zeta v_0,B(\zeta w))
=P(\zeta v_0,w).
\]
Thus invariance under the diagonal circle is equivalent to
invariance under the circle on $V_0$. By continuity,
\[
\mathbb R[V_{\mathbb R}]^{\widehat H}
=\mathbb R[V_{\mathbb R}]^{U(1)_{V_0}\times H}.
\]

By averaging over the closure of each factor group, we see
that the invariants of the factors generate the algebra.
We then obtain the stated generators from
Lemmas~\ref{lem:mok-flat-invariants}, Lemma~\ref{lem:projective-holonomy} and Lemma
\ref{lem:mok-symmetric-invariants}.
\end{proof}

\subsection{Classification of K\"ahler--Berwald metrics with
nonnegative Kobayashi curvature}
\label{subsec:mok-parameter-space}

Put
\[
s(v)=|v_0|^2+\sum_{\alpha=1}^{m}a_\alpha(v_\alpha)
             +\sum_{\beta=1}^{\ell}A_{\beta,1}(w_\beta)
     =\widetilde h_p(v,v).
\]
For $v\ne0$, set
\[
B_0=\frac{C_0}{s},\qquad
b_\alpha=\frac{a_\alpha}{s},\qquad
\rho_\beta=\frac{A_{\beta,1}}{s}.
\]
Since $\varepsilon_\beta=1$ on the symmetric factors of the
Mok theorem and $\kappa_\beta=2/c_\beta$, we have
\[
Z_{\beta,j}
:=\frac{c_\beta^{j-1}A_{\beta,j}}{s^j}
=\frac{\kappa_\beta^{1-j}}{s^j}
 h'_\beta\bigl((R^{h'_\beta}_{w_\beta})^{j-1}w_\beta,w_\beta\bigr),
\qquad 1\le j\le d_\beta.
\]
In particular, $Z_{\beta,1}=\rho_\beta$.

At the fixed point $p\in\widetilde M$, we write
$V=T_p^{1,0}\widetilde M$ and define
\[
\Pi\colon V\setminus\{0\}\longrightarrow\mathbb R^N,\qquad
\Pi(v)=(B_0,b,Z),\qquad
N=k^2+m+\sum_{\beta=1}^{\ell}d_\beta.
\]
where we use the $k^2$ real coordinates of the Hermitian
matrix $B_0$. Since $\Pi(\lambda v)=\Pi(v)$ for every
$\lambda\in\mathbb C^*$, we have
\[
\mathcal E_M:=\Pi(V\setminus\{0\})=\Pi(\Sigma_M),\qquad
\Sigma_M:=\{v\in V:s(v)=1\}.
\]
Thus $\mathcal E_M$ is compact as the continuous image of
the unit sphere $\Sigma_M$.

For each $x\in\widetilde M$, we define $\Pi_x$ on
$T_x^{1,0}\widetilde M\setminus\{0\}$ by the same formulas.
The parallel transport preserves the flat coordinates, the
metric on each factor, and the curvature tensors of the
symmetric factors. Thus, for the parallel transport $P_\gamma$
along a path from $x$ to $y$, we have
\[
\Pi_y(P_\gamma v)=\Pi_x(v).
\]
In particular, for each $x\in\widetilde M$, we have
\[
\Pi_x\bigl(T_x^{1,0}\widetilde M\setminus\{0\}\bigr)=\mathcal E_M.
\]

\begin{proposition}\label{prop:mok-parameter-space}
A tuple $(B_0,b,Z)$ belongs to $\mathcal E_M$ if and only if
\[
B_0\ge0,\qquad \operatorname{rank}B_0\le1,\qquad
b_\alpha\ge0,\qquad
\operatorname{tr}B_0+\sum_\alpha b_\alpha
+\sum_\beta Z_{\beta,1}=1,
\]
and, for each $\beta$, there exist nonnegative numbers
$\lambda_{\beta,1},\ldots,\lambda_{\beta,d_\beta}$ such that
\[
Z_{\beta,j}=\sum_{\nu=1}^{d_\beta}\lambda_{\beta,\nu}^{\,j},
\qquad 1\le j\le d_\beta.
\]
\end{proposition}

\begin{proof}
Let $v\in\Sigma_M$. Since $s(v)=1$, we have
\[
B_0=v_0v_0^*,\qquad b_\alpha=a_\alpha(v_\alpha),
\qquad Z_{\beta,1}=A_{\beta,1}(w_\beta).
\]
Thus $B_0\ge0$, $\operatorname{rank}B_0\le1$, and
$b_\alpha\ge0$. By $\operatorname{tr}B_0=|v_0|^2$, we have
\[
\operatorname{tr}B_0+\sum_\alpha b_\alpha
+\sum_\beta Z_{\beta,1}=s(v)=1.
\]
Let $t_{\beta,\nu}$ be the Jordan spectral coordinates of
$w_\beta$ and put $\lambda_{\beta,\nu}=c_\beta t_{\beta,\nu}^2$.
By the spectral formula, we have
\[
Z_{\beta,j}=c_\beta^{j-1}A_{\beta,j}(w_\beta)
=\sum_{\nu=1}^{d_\beta}\lambda_{\beta,\nu}^{\,j}.
\]

Conversely, let $(B_0,b,Z)$ satisfy the stated conditions.
We choose $v_0$ and $v_\alpha$ so that $v_0v_0^*=B_0$ and
$a_\alpha(v_\alpha)=b_\alpha$. For each $\beta$, we set
\[
w_\beta=\sum_{\nu=1}^{d_\beta}
\sqrt{\lambda_{\beta,\nu}/c_\beta}\,e_\nu.
\]
By the spectral formula, we have
$A_{\beta,1}(w_\beta)=\sum_\nu\lambda_{\beta,\nu}=Z_{\beta,1}$.
Thus
\[
s(v)=\operatorname{tr}B_0+\sum_\alpha b_\alpha
+\sum_\beta Z_{\beta,1}=1.
\]
By the definition of $\Pi$, we have $\Pi(v)=(B_0,b,Z)$.
\end{proof}

A $\widehat H$-invariant function on $\Sigma_M$ is constant
on each orbit. We can therefore use $\mathcal E_M$ to
describe such functions by the following proposition.

\begin{proposition}\label{prop:mok-orbit-separation}
For $v,v'\in\Sigma_M$, we have $\Pi(v)=\Pi(v')$ if and only if
$v$ and $v'$ lie in the same $\widehat H$-orbit. Thus $\Pi$
induces a homeomorphism
\[
\overline\Pi\colon\Sigma_M/\widehat H\longrightarrow\mathcal E_M,
\qquad
\overline\Pi([v])=\Pi(v).
\]
\end{proposition}

\begin{proof}
By construction, $\Pi$ is constant on $\widehat H$-orbits.
To prove the converse, we take $v=(v_0,w)$ and
$v'=(v'_0,w')$ in $\Sigma_M$ with $\Pi(v)=\Pi(v')$.
From $v_0v_0^*=v'_0(v'_0)^*$, we get
$v'_0=\zeta v_0$ for some $\zeta\in U(1)$.

On each projective factor, we have
$a_\alpha(v_\alpha)=a_\alpha(v'_\alpha)$. By
Lemma~\ref{lem:projective-holonomy}, we get
$v'_\alpha\in H_\alpha\cdot v_\alpha$.
On each symmetric factor, equality of the $Z_{\beta,j}$
gives equality of the $A_{\beta,j}$. By Newton's identities
and the Weyl group action, we get
$w'_\beta\in H'_\beta\cdot w_\beta$.
Thus $w'$ lies in the $H$-orbit of $w$.
By the proof of Lemma~\ref{lem:mok-phase-transfer}, $w'$ and
$\zeta^{-1}w'$ lie in the same $H$-orbit. Hence we can choose
$B\in H$ such that
\[
Bv=(v_0,\zeta^{-1}w'),\qquad \zeta Bv=v'.
\]
Thus $v$ and $v'$ lie in the same $\widehat H$-orbit.

We therefore obtain a continuous bijection
$\overline\Pi\colon\Sigma_M/\widehat H\to\mathcal E_M$.
Since $\Sigma_M/\widehat H$ is compact and $\mathcal E_M$
is Hausdorff, it follows that $\overline\Pi$ is a homeomorphism.
\end{proof}

By Proposition~\ref{prop:mok-orbit-separation}, we can express
any continuous $\widehat H$-invariant function on $\Sigma_M$
as a continuous function of $\Pi(v)$. For a function homogeneous
of degree two, its values on $\Sigma_M$ determine it on all of $V$.

\begin{theorem}\label{thm:mok-profile}
Let $G_p\colon V\to[0,\infty)$ be continuous. Suppose that
\[
G_p(\lambda v)=|\lambda|^2G_p(v),\qquad
G_p(Bv)=G_p(v)
\]
for all $v\in V$, $\lambda\in\mathbb C$, and $B\in H$.
Then there is a unique continuous function
$\varphi\colon\mathcal E_M\to[0,\infty)$ such that
\[
G_p(v)=s(v)\varphi(\Pi(v)),\qquad v\in V\setminus\{0\}.
\]
\end{theorem}
\begin{proof}
By complex homogeneity, $G_p$ is invariant under the diagonal
circle. Since $G_p$ is also continuous and $H$-invariant,
it is $\widehat H$-invariant. By
Proposition~\ref{prop:mok-orbit-separation}, we obtain a unique
continuous function $\varphi\colon\mathcal E_M\to[0,\infty)$
such that
\[
G_p(u)=\varphi(\Pi(u)),\qquad u\in\Sigma_M.
\]

For $v\ne0$, we set $u=v/\sqrt{s(v)}$. Then $u\in\Sigma_M$
and $\Pi(u)=\Pi(v)$. By homogeneity, we have
\[
G_p(v)=s(v)G_p(u)=s(v)\varphi(\Pi(v)).
\]
\end{proof}

\begin{proposition}\label{prop:mok-smooth-profile}
Let $\varphi$ be the continuous function given by
Theorem~\ref{thm:mok-profile}. If $G_p$ is smooth on
$V\setminus\{0\}$, then $\varphi$ has a smooth real-valued
extension to an open neighborhood of $\mathcal E_M$ in
$\mathbb R^N$.
If $G_p=F^2(p,\cdot)$ for a K\"ahler--Berwald metric $F$ on
$\widetilde M$ compatible with $\widetilde h$, then
\[
F^2(x,v)=s_x(v)\varphi(\Pi_x(v)),
\qquad 0\ne v\in T_x^{1,0}\widetilde M,
\]
where $s_x(v)=\widetilde h_x(v,v)$.
\end{proposition}

\begin{proof}
Suppose first that $G_p$ is smooth on $V\setminus\{0\}$. We define a polynomial map $\mathcal P\colon V_{\mathbb R}\to\mathbb R^N$. Its components are the real coordinates of $C_0$
and the functions $a_\alpha$ and $c_\beta^{j-1}A_{\beta,j}$.  By
Lemma~\ref{lem:mok-phase-transfer}, these coordinates generate
the algebra of $\widehat H$-invariant real polynomials.
On $\Sigma_M$, we have $\mathcal P=\Pi$.

We take a smooth function $\chi\colon\mathbb R\to\mathbb R$
with $\chi=0$ near $0$ and $\chi=1$ near $1$. Then $\chi(s)G_p$ is smooth and $\widehat H$-invariant
on all of $V$. By Schwarz's theorem (\cite{Schwarz}), we have
\[
\chi(s)G_p=\Phi\circ\mathcal P
\]
for some $\Phi\in C^\infty(\mathbb R^N)$. On $\Sigma_M$, we have $\chi(s)=1$ and $\mathcal P=\Pi$. Thus
\[
\varphi\circ\Pi=G_p|_{\Sigma_M}=\Phi\circ\Pi.
\]
Since $\Pi(\Sigma_M)=\mathcal E_M$, we get
$\varphi=\Phi|_{\mathcal E_M}$.

Now suppose $G_p=F^2(p,\cdot)$. We take a path $\gamma$
from $p$ to $x$ and write $P_\gamma$ for the parallel transport
along $\gamma$. By \eqref{eq:parallel-extension-minkowski},
for $v\ne0$ we have
\[
\begin{aligned}
F^2(x,v)
&=G_p(P_\gamma^{-1}v)\\
&=s(P_\gamma^{-1}v)\varphi\bigl(\Pi(P_\gamma^{-1}v)\bigr)\\
&=s_x(v)\varphi(\Pi_x(v)).
\end{aligned}
\]
The last equality follows from
$s(P_\gamma^{-1}v)=s_x(v)$ and
$\Pi(P_\gamma^{-1}v)=\Pi_x(v)$.
\end{proof}

We call a function on $\mathcal E_M$ smooth if it extends
smoothly to an open neighborhood of $\mathcal E_M$ in
$\mathbb R^N$. For a smooth positive function $\varphi$ on
$\mathcal E_M$, set $G_p(v)=s(v)\varphi(\Pi(v))$. The strong
pseudoconvexity condition is
\[
\left(\frac{\partial^2 G_p}{\partial v^i\,\partial\bar v^j}\right)>0
\qquad\text{for every }v\in V\setminus\{0\}.
\]

Let $(M,h)$ be a compact connected K\"ahler manifold with
nonnegative holomorphic bisectional curvature. Let
$(\widetilde M,\widetilde h)$ be its universal cover with the
lifted metric. By Mok's theorem (\cite{Mok1988}), we fix a
holomorphic isometry
\[
I\colon(\widetilde M,\widetilde h)
\longrightarrow(M_{\mathrm{prod}},h_{\mathrm{prod}}),
\]
where
\[
\begin{aligned}
M_{\mathrm{prod}}
&=\mathbb C^k\times\prod_{\alpha=1}^{m}\mathbb{CP}^{n_\alpha}
              \times\prod_{\beta=1}^{\ell}S_\beta,\\
h_{\mathrm{prod}}
&=h_0\oplus\bigoplus_{\alpha=1}^{m}h_\alpha
     \oplus\bigoplus_{\beta=1}^{\ell}h'_\beta.
\end{aligned}
\]
Here $h_0$ is a flat metric, each $h_\alpha$ has nonnegative holomorphic
bisectional curvature, and each $(S_\beta,h'_\beta)$ is an
irreducible compact Hermitian symmetric space of rank at least two.

Fix $q\in M_{\mathrm{prod}}$ and set $V=T_q^{1,0}M_{\mathrm{prod}}$.
For $0\ne v\in T_y^{1,0}M_{\mathrm{prod}}$, define
\[
s_y(v)=h_{\mathrm{prod},y}(v,v),\qquad \Pi_y(v)=(B_0,b,Z),
\]
where $\Pi_y$ is obtained from the normalized invariants
of the product components of $v$.
The parameter space $\mathcal E_M$ is the image of the unit sphere
in $V$ under $\Pi_q$.

For a positive smooth function $\varphi$ on $\mathcal E_M$, we set
\[
F_\varphi^2(y,v)=s_y(v)\varphi(\Pi_y(v))
\quad(v\ne0),\qquad F_\varphi(y,0)=0.
\]
The vertical Levi form of $F_\varphi^2$ is required to be
positive definite on $V\setminus\{0\}$.
Since the parallel transport preserves
$s_y$ and $\Pi_y$, Theorem~\ref{thm:holonomy-minkowski-correspondence}
implies that $F_\varphi$ is a strongly pseudoconvex
K\"ahler--Berwald metric compatible with $h_{\mathrm{prod}}$.

\begin{lemma}\label{lem:transport-compatible-berwald}
Let $I\colon(M,h)\to(N,k)$ be a holomorphic isometry of
K\"ahler manifolds. If $F$ is a strongly pseudoconvex
K\"ahler--Berwald metric compatible with $h$, then
$F'=(I^{-1})^*F$ is a strongly pseudoconvex K\"ahler--Berwald
metric compatible with $k$. The map $I$ preserves the
Kobayashi and holomorphic sectional curvatures.
\end{lemma}

\begin{proof}
Since each $dI_x$ is a complex linear isomorphism, $F'$ is a
strongly pseudoconvex complex Finsler metric.
Let $\gamma$ be a path from $x$ to $z$. Since $I$ is a
holomorphic isometry, we have
\[
P_{I\circ\gamma}^{k}\circ dI_x=dI_z\circ P_\gamma^h.
\]
Put $w=dI_xv$. Since $F$ is compatible with $h$, we get
\[
\begin{aligned}
F'\bigl(I(z),P_{I\circ\gamma}^{k}w\bigr)
&=F'\bigl(I(z),dI_zP_\gamma^h v\bigr)\\
&=F(z,P_\gamma^h v)\\
&=F(x,v)=F'(I(x),w).
\end{aligned}
\]
Thus the parallel transport for $k$ preserves $F'$. By
Theorem~\ref{thm:holonomy-minkowski-correspondence}, $F'$ is
K\"ahler--Berwald and compatible with $k$.

The maps $dI_x$ identify the curvature operators of $h$ and $k$
and the vertical Levi forms of $F^2$ and $F'^2$. By the curvature
formulas, $I$ preserves the Kobayashi and holomorphic sectional
curvatures.
\end{proof}

\begin{theorem}[= Theorem~\ref{intro:mok}]
\label{thm:finsler-mok-uniformization}
Let $\widetilde F$ be a strongly pseudoconvex K\"ahler--Berwald
metric on $\widetilde M$ compatible with $\widetilde h$.
Then there is a unique positive smooth function $\varphi$ on
$\mathcal E_M$ such that
\[
I\colon(\widetilde M,\widetilde F)
\longrightarrow(M_{\mathrm{prod}},F_\varphi)
\]
is a holomorphic isometry.
\end{theorem}

\begin{proof}
We set $\widehat F=(I^{-1})^*\widetilde F$. By
Lemma~\ref{lem:transport-compatible-berwald}, $\widehat F$
is a strongly pseudoconvex K\"ahler--Berwald metric compatible
with $h_{\mathrm{prod}}$.
Put $G_q=\widehat F^2(q,\cdot)$. By Theorem~\ref{thm:mok-profile}
and Proposition~\ref{prop:mok-smooth-profile}, we get a unique
smooth function $\varphi$ on $\mathcal E_M$ such that
\[
G_q(v)=s_q(v)\varphi(\Pi_q(v)),\qquad v\ne0.
\]
On the unit sphere at $q$, we have $s_q=1$ and $G_q>0$.
Since the image of this sphere under $\Pi_q$ is $\mathcal E_M$,
we have $\varphi>0$ on $\mathcal E_M$. So
$F_\varphi^2(q,\cdot)=G_q$ and  $F_\varphi^2$ satisfies the
Levi condition at $q$.

Let $P_\gamma$ be the parallel transport from $q$ to $y$. Since
it preserves both metrics, we have
\[
\widehat F^2(y,v)=G_q(P_\gamma^{-1}v)=F_\varphi^2(y,v).
\]
Thus $I\colon(\widetilde M,\widetilde F)\to
(M_{\mathrm{prod}},F_\varphi)$ is a holomorphic isometry.
\end{proof}

\subsection{Explicit examples of K\"{a}hler-Berwald metric with nonnegative curvature}
\label{sec:compact-curvature-examples}

\begin{example}
\label{ex:compact-flat-product}
Let
\begin{equation}\label{eq:compact-example-product}
M=\mathbb C^{n_1}\times\cdots\times\mathbb C^{n_r},
\qquad r\ge2,\quad n_j\ge1.
\end{equation}
Let $h_j$ be the standard Hermitian metric on $\mathbb C^{n_j}$
and let $h=h_1\oplus\cdots\oplus h_r$ be the Euclidean product metric.
For $a>2$, set $s_j=h_j(v_j,v_j)=\|v_j\|^2$ and
$s=\sum_{j=1}^r s_j$. Define
\begin{equation}\label{eq:compact-product-explicit}
F(z,v)=\left[(1+a)s^2-a\sum_{j=1}^r s_j^2\right]^{1/4}.
\end{equation}
Then $F$ is a complete, strongly pseudoconvex, nonconvex complex
Minkowski metric. Its curvatures satisfy
\[
\Phi_F=K_F=0.
\]
\end{example}

\begin{proof}
For $v\ne0$, put $X=\sum_j s_j^2/s^2$ and
$f_a(t)=\sqrt{1+a(1-t)}$. Then $F^2=sf_a(X)$.
Set $q_a=-f_a'/f_a$. For $t\in[1/r,1]$, we have
\[
q_a(t)=\frac{a}{2[1+a(1-t)]}>0,\qquad
2(1-t)q_a(t)=\frac{(1-t)q_a'(t)}{q_a(t)}
=\frac{a(1-t)}{1+a(1-t)}<1.
\]
Thus condition \textup{(B)} holds, and $q_a(1/2)=a/(a+2)>1/2$.
By Proposition~\ref{prop:product-profiles},  $F$ is  a complete strongly
pseudoconvex and nonconvex K\"ahler--Berwald metric.

Since $F(z,v)$ depends only on $v$, $F$ is a complex Minkowski metric.
 Since $h$ is flat, we have
$\Phi_F=K_F=0$ by Corollary~\ref{cor:griff} and \eqref{eq:HSC}.
\end{proof}

Lattice translations preserve $F$, so the metric defined by
\eqref{eq:compact-product-explicit} descends to any product
of flat complex tori obtained by taking lattice quotients
of the factors.

\begin{example}
\label{ex:compact-flat-projective-product}
Let
\[
M=\mathbb C^k\times\prod_{j=1}^m\mathbb{CP}^{n_j},
\qquad k,m,n_j\ge1.
\]
Let $h=\bigoplus_{j=0}^m h_j$, where $h_0$ is the Euclidean
metric on $\mathbb C^k$ and $h_j$ for $j\ge1$ is the
Fubini--Study metric with holomorphic sectional curvature $4$.
For $v=(v_0,\ldots,v_m)$, put $s_j=h_j(v_j,v_j)$ and
$s=\sum_{j=0}^m s_j$. For $a>2$, the function
\[
F(z,v)=\left[(1+a)s^2-a\sum_{j=0}^m s_j^2\right]^{1/4}
\]
is a complete  strongly pseudoconvex and  nonconvex
K\"ahler--Berwald metric compatible with $h$. It satisfies
\[
\Phi_F\ge0,\qquad 0\le K_F\le4.
\]
\end{example}

\begin{proof}
For $v\ne0$, put $X=\sum_{j=0}^m s_j^2/s^2$. Then
$F^2=sf_a(X)$, where $f_a(t)=\sqrt{1+a(1-t)}$.
By Example~\ref{ex:compact-flat-product}, condition \textup{(B)}
holds and $q_a(1/2)>1/2$.
By  Proposition~\ref{prop:product-profiles}, $F$ is a complete  strongly pseudoconvex and  nonconvex
K\"ahler--Berwald metric compatible with $h$.
 The product metric $h$ has nonnegative holomorphic
bisectional curvature, so $\Phi_F\ge0$ by Corollary~\ref{cor:griff}.

Put $t_j=s_j/s$, so that $\sum_{j=0}^m t_j=1$ and
$X=\sum_{j=0}^m t_j^2$. For our choice of $f_a$,
by \eqref{eq:product-example-curvature} we have
\[
K_F=\sum_{j=0}^m c_jw_j,\qquad
w_j=\frac{t_j^2[1+a(1-t_j)]}{f_a(X)^3}.
\]
Since $c_0=0$ and $c_j=4$ for $j\ge1$, we have
$$0\le K_F=4\sum_{j=1}^m w_j.$$
By using $t_j^2\le t_j$, we get
\[
\sum_{j=0}^m w_j
\le \frac{\sum_{j=0}^m t_j[1+a(1-t_j)]}{f_a(X)^3}
=\frac{1+a(1-X)}{f_a(X)^3}
=\frac{1}{f_a(X)}
\le 1.
\]
Hence $0\le K_F\le4$.
\end{proof}

\begin{example}
\label{ex:compact-nonconvex}
Let $M=\operatorname{Gr}(2,\mathbb C^4)\times
\operatorname{Gr}(2,\mathbb C^4)$. Let $h_0$ be the canonical
K\"ahler metric on each factor and let $h=h_0\oplus h_0$.
For $v=(v_1,v_2)$, set $s_j=h_0(v_j,v_j)$ for $j=1,2$.
For $a>2$, put
\[
F(z,v)=\left[s_1^2+2(1+a)s_1s_2+s_2^2\right]^{1/4}.
\]
Then $F$ is a complete  strongly pseudoconvex  and  nonconvex
K\"ahler--Berwald metric compatible with $h$. It satisfies
\[
\Phi_F\ge0,\qquad (1+a/2)^{-1/2}\le K_F\le4.
\]
\end{example}

\begin{proof}
For $v\ne0$, put $s=s_1+s_2$ and $X=(s_1^2+s_2^2)/s^2$.
Then $F^2=sf_a(X)$, where $f_a(t)=\sqrt{1+a(1-t)}$.
By the calculation in Example~\ref{ex:compact-flat-product},
condition \textup{(B)} holds and $q_a(1/2)>1/2$.
Thus Proposition~\ref{prop:product-profiles} gives the stated
metric properties.

At $E\in\operatorname{Gr}(2,\mathbb C^4)$, a tangent vector is
a linear map from $E$ to $E^\perp$. In orthonormal bases of
these two spaces, it is represented by a matrix $V$.
In the local matrix coordinate $Z$ centered at $E$, the
K\"ahler potential is $\log\det(I+Z^*Z)$. At $Z=0$, we have
\[
h_0(V,V)=\operatorname{tr}(V^*V),\qquad
R^{h_0}(V,\bar V)W=VV^*W+WV^*V.
\]
Thus $h_0$ has nonnegative holomorphic bisectional curvature,
so $\Phi_F\ge0$ by Corollary~\ref{cor:griff}.
For $v_j\ne0$, with matrix $V_j$, we have
\[
c_j:=K_{h_0}(v_j)
=\frac{4\operatorname{tr}((V_j^*V_j)^2)}{s_j^2}\in[2,4].
\]

Put $t_j=s_j/s$, $G=F^2$, and $P_j=R^{h_0}(v_j,\bar v_j)v_j$.
For $v_j\ne0$, we have
\[
(\partial_{v_j}s_j)(P_j)=h_0(P_j,v_j)=\frac{c_j}{2}s_j^2.
\]
By \eqref{eq:HSC} and the chain rule for $G=sf_a(X)$, we obtain
\[
K_F=\frac{2(\partial_vG)(P)}{G^2}=c_1w_1+c_2w_2,\qquad
w_j=\frac{t_j^2[1+a(1-t_j)]}{f_a(X)^3}.
\]
When $v_j=0$, we have $w_j=0$ and may set $c_j=2$.
The weights depend only on $t_1,t_2$ and $f_a$. Applying
Proposition~\ref{prop:product-profile-curvature} to two
factors of constant curvature $1$ gives
\[
\frac{1}{2\sqrt{1+a/2}}\le w_1+w_2\le1.
\]
Hence
\[
\frac{1}{\sqrt{1+a/2}}
\le 2(w_1+w_2)\le K_F\le4(w_1+w_2)\le4.
\]
\end{proof}

\paragraph*{\bf AI-assisted preparation.}
The authors used ChatGPT as an auxiliary tool in this work.
All mathematical results, proofs, and final manuscript content
were independently verified by the authors, who take full responsibility for the manuscript.

\raggedbottom

\end{document}